\documentclass[10pt,a4paper,twoside,fleqn]{article}

\usepackage[T1]{fontenc}
\usepackage[utf8]{inputenc}
\usepackage{lmodern}
\usepackage{amsmath,amssymb,amsfonts,amsthm,mathrsfs,mathtools,array}
\mathtoolsset{showonlyrefs=true}
\allowdisplaybreaks[4]
\DeclareFontFamily{U}{rsfs}{\skewchar\font127}
\DeclareFontShape{U}{rsfs}{m}{n}
  {<-6.5>rsfs5<6.5-8>rsfs7<8->rsfs10}{}
\usepackage[a4paper,twoside,inner=32mm,outer=38mm,
  top=34.8mm,textheight=224mm,headheight=13pt,headsep=10mm]{geometry}
\usepackage{microtype}
\usepackage{xcolor}
\usepackage{titlesec}
\usepackage{eso-pic}
\usepackage{cite}
\usepackage[unicode,breaklinks=true]{hyperref}
\hypersetup{
  colorlinks=true,
  citecolor=blue,
  linkcolor=red,
  urlcolor=black,
  pdftitle={The distribution of Kameko isomorphisms, complete computation of the fourth algebraic transfer, and a second counterexample to Singer's conjecture},
  pdfauthor={Đặng Võ Phúc},
  pdfsubject={Algebraic topology; Steenrod algebra; algebraic transfers},
  pdfkeywords={Steenrod algebra, Peterson hit problem, Kameko homomorphism, algebraic transfer, lambda algebra, binary expansion}}
\usepackage{etoolbox}
\usepackage{orcidlink}
\appto\UrlBreaks{%
  \do\a\do\b\do\c\do\d\do\e\do\f\do\g\do\h\do\i\do\j\do\k\do\l\do\m%
  \do\n\do\o\do\p\do\q\do\r\do\s\do\t\do\u\do\v\do\w\do\x\do\y\do\z%
  \do\A\do\B\do\C\do\D\do\E\do\F\do\G\do\H\do\I\do\J\do\K\do\L\do\M%
  \do\N\do\O\do\P\do\Q\do\R\do\S\do\T\do\U\do\V\do\W\do\X\do\Y\do\Z%
  \do\0\do\1\do\2\do\3\do\4\do\5\do\6\do\7\do\8\do\9}

\definecolor{referenceyellow}{rgb}{0.99,0.78,0.07}
\definecolor{referencegray}{HTML}{4F4F54}
\definecolor{doigreen}{RGB}{0,128,0}
\definecolor{referencerule}{rgb}{0.51,0.50,0.52}

\makeatletter
\renewcommand{\normalsize}{%
  \@setfontsize\normalsize{10pt}{13pt}%
  \abovedisplayskip=8pt plus 2pt minus 3pt
  \abovedisplayshortskip=0pt plus 2pt
  \belowdisplayshortskip=6pt plus 2pt minus 3pt
  \belowdisplayskip=8pt plus 2pt minus 3pt
  \let\@listi\@listI}
\renewcommand{\small}{\@setfontsize\small{9pt}{12pt}}
\renewcommand{\footnotesize}{\@setfontsize\footnotesize{8pt}{10pt}}
\makeatother
\normalsize
\newcommand{\sectionnumberbox}[1]{%
  \begingroup\setlength{\fboxsep}{0pt}%
  \colorbox{referenceyellow}{%
    \rule[-2.2pt]{0pt}{14.333pt}\makebox[16.56pt][c]{#1}}%
  \endgroup}
\titleformat{\section}
  {\normalfont\sffamily\bfseries\fontsize{12}{15}\selectfont}
  {\sectionnumberbox{\thesection}}{13.2pt}{}
\titlespacing*{\section}{0pt}{18pt plus 4pt minus 2pt}{9pt plus 2pt minus 1pt}
\titleformat{\subsection}
  {\normalfont\sffamily\bfseries\fontsize{12}{15}\selectfont}
  {\thesubsection}{1em}{}
\titlespacing*{\subsection}{0pt}{12pt plus 3pt minus 2pt}{7pt plus 2pt minus 1pt}

\titleformat{\subsubsection}
  {\normalfont\sffamily\bfseries\fontsize{10.5}{13}\selectfont}
  {\thesubsubsection}{1em}{}
\titlespacing*{\subsubsection}{0pt}{10pt plus 3pt minus 2pt}{6pt plus 2pt minus 1pt}

\newtheoremstyle{referenceplain}{6pt plus 2pt minus 1pt}{6pt plus 2pt minus 1pt}
  {\itshape}{}{\sffamily\bfseries}{.}{0.5em}
  {\textcolor{referencegray}{\ensuremath{\blacktriangleright}}\nobreak\hspace{0.4em}%
   \thmname{#1}\thmnumber{ #2}\thmnote{\normalfont\ (#3)}}
\newtheoremstyle{referenceremark}{6pt plus 2pt minus 1pt}{6pt plus 2pt minus 1pt}
  {\normalfont}{}{\sffamily\bfseries}{.}{0.5em}
  {\textcolor{referencegray}{\ensuremath{\blacktriangleright}}\nobreak\hspace{0.4em}%
   \thmname{#1}\thmnumber{ #2}\thmnote{\normalfont\ (#3)}}
\theoremstyle{referenceplain}
\newtheorem{theorem}{Theorem}[section]
\newtheorem{proposition}[theorem]{Proposition}
\newtheorem{lemma}[theorem]{Lemma}
\newtheorem{corollary}[theorem]{Corollary}
\newtheorem{conjecture}[theorem]{Conjecture}
\theoremstyle{referenceremark}
\newtheorem{definition}[theorem]{Definition}
\newtheorem{example}[theorem]{Example}
\newtheorem{remark}[theorem]{Remark}
\newtheorem*{remark*}{Remark}
\numberwithin{equation}{section}

\makeatletter
\renewenvironment{proof}[1][\proofname]{%
  \par\pushQED{\qed}\normalfont
  \topsep=6pt plus 2pt\trivlist
  \item[\hskip\labelsep\sffamily\bfseries\color{referencegray}#1\@addpunct{.}]\ignorespaces
}{\popQED\endtrivlist\@endpefalse}
\makeatother

\newcommand{\F}{\mathbb F_2}
\newcommand{\A}{\mathscr A}
\newcommand{\GL}{\operatorname{GL}}
\newcommand{\Hom}{\operatorname{Hom}}
\newcommand{\Ext}{\operatorname{Ext}}
\newcommand{\Tor}{\operatorname{Tor}}
\newcommand{\Tr}{\operatorname{Tr}}
\newcommand{\Sq}{\operatorname{Sq}}
\newcommand{\im}{\operatorname{Im}}
\newcommand{\coker}{\operatorname{Coker}}
\newcommand{\id}{\operatorname{id}}
\newcommand{\T}{\mathcal{T}}
\newcommand{\K}{\mathcal{K}}

\newcommand{\doilink}[2]{\href{#1}{\textcolor{doigreen}{\nolinkurl{#2}}}}
\newcommand{\doiurl}[1]{\href{#1}{\textcolor{doigreen}{\nolinkurl{#1}}}}

\newcommand{\papertitle}{The distribution of Kameko isomorphisms,\\ complete computation of the fourth\\ algebraic transfer, and a second\\ counterexample to Singer's conjecture}
\newcommand{\runningtitle}{Kameko isomorphisms and algebraic transfers}
\newcommand{\authorname}{\DJ\d{\u a}ng V\~o Ph\'uc}
\newcommand{\runningauthor}{\DJ\d{\u a}ng V\~o Ph\'uc}
\newcommand{\affiliation}{Department of Mathematics, FPT University, An Phu Thinh New Urban Area, Quy Nhon, Vietnam}
\newcommand{\emailaddress}{dangphuc150488@gmail.com}
\newcommand{\orcididentifier}{0000-0002-6885-3996}
\newcommand{\subjectclasses}{Primary 55S10, 55T15; Secondary 11B83, 20G05, 55S05}
\newcommand{\paperkeywords}{Steenrod algebra, Peterson hit problem, Kameko homomorphism, algebraic transfer, lambda algebra, binary expansion}
\title{\papertitle}
\author{\authorname}
\date{}

\makeatletter
\def\referenceheadfont{\normalfont\sffamily\bfseries\fontsize{10.5}{13}\selectfont}
\def\ps@reference{%
  \let\@mkboth\@gobbletwo
  \def\@oddhead{\referenceheadfont\runningauthor\hfil
    \rlap{\hspace{14mm}\thepage}}%
  \def\@evenhead{\referenceheadfont
    \llap{\thepage\hspace{12.617mm}}\runningtitle\hfil}%
  \let\@oddfoot\@empty\let\@evenfoot\@empty}
\makeatother
\providecommand{\sectionmark}[1]{}
\renewcommand{\sectionmark}[1]{\markboth{#1}{#1}}
\providecommand{\subsectionmark}[1]{}
\renewcommand{\subsectionmark}[1]{}
\newsavebox{\sectionfooterbox}
\newlength{\sectionfooterwidth}
\newcommand{\sectionfooter}{%
  \begingroup
  \sbox{\sectionfooterbox}{%
    \normalfont\sffamily\bfseries\fontsize{8}{10}\selectfont
    \color{black}\strut\leftmark}%
  \setlength{\sectionfooterwidth}{\wd\sectionfooterbox}%
  \addtolength{\sectionfooterwidth}{6mm}%
  \ifdim\sectionfooterwidth<38mm\relax
    \setlength{\sectionfooterwidth}{38mm}%
  \fi
  \setlength{\fboxsep}{0pt}%
  \AtPageLowerLeft{%
    \put(\LenToUnit{\dimexpr\paperwidth-\sectionfooterwidth\relax},%
         \LenToUnit{20.522mm}){%
      \colorbox{referenceyellow}{%
        \vbox to6.678mm{\vfil
          \hbox to\sectionfooterwidth{\hfil\usebox{\sectionfooterbox}\hfil}%
          \vfil}}}}%
  \endgroup}
\AddToShipoutPictureBG{\sectionfooter}

\newcommand{\ruledheading}[1]{%
  \par\addvspace{9pt}\noindent
  \begingroup
  \setlength{\fboxsep}{0pt}%
  \hbox to \linewidth{%
    \rlap{\raisebox{0.5ex}{\textcolor{referencerule}{\rule{\linewidth}{1pt}}}}%
    \hspace{7mm}%
    \colorbox{white}{\hspace{1.5mm}%
      {\normalfont\sffamily\bfseries\fontsize{10.5}{13}\selectfont #1}%
      \hspace{1.5mm}}\hfil}%
  \endgroup\par\nobreak\vspace{5pt}}
\renewcommand{\maketitle}{%
  \thispagestyle{empty}%
  \begingroup
  \parindent=0pt\raggedright
  \vspace*{-10.988mm}%
  {\sffamily\bfseries\boldmath\fontsize{17.28}{22}\selectfont\papertitle\par}%
  \vspace{10pt}%
  {\normalfont\bfseries\fontsize{12}{15}\selectfont
    \authorname\nobreak\hspace{0.4em}\orcidlink{\orcididentifier}\par}%
  {\small\affiliation\par}%
  \vspace{2pt}%
  {\small\href{mailto:\emailaddress}{\nolinkurl{dangphuc150488@gmail.com}}\par}%
  \endgroup\vspace{3pt}}
\renewenvironment{abstract}{%
  \ruledheading{Abstract}\begingroup\small\parindent=0pt\ignorespaces
}{\par\endgroup\vspace{8pt}}
\newcommand{\abstractmetadata}{%
  \begingroup\small\parindent=0pt
  {\sffamily\bfseries\color{referencegray}2020 Mathematics Subject Classification}%
  \enspace\subjectclasses\par\vspace{8pt}%
  {\sffamily\bfseries\color{referencegray}Keywords and phrases}%
  \enspace\paperkeywords\par
  \endgroup}

\makeatletter
\renewcommand{\@biblabel}[1]{{\sffamily\bfseries\color{referencegray}#1}}
\renewenvironment{thebibliography}[1]{%
  \ruledheading{References}\sectionmark{\refname}\small
  \list{\@biblabel{\@arabic\c@enumiv}}{%
    \setlength{\labelwidth}{6mm}%
    \setlength{\labelsep}{2.5mm}%
    \setlength{\leftmargin}{8.5mm}%
    \setlength{\itemindent}{0pt}%
    \setlength{\itemsep}{2pt plus 1pt}%
    \setlength{\parsep}{0pt}%
    \setlength{\topsep}{0pt}%
    \usecounter{enumiv}%
    \let\p@enumiv\@empty\renewcommand{\theenumiv}{\@arabic\c@enumiv}}%
  \sloppy\clubpenalty=4000\widowpenalty=4000\sfcode`\.=1000\relax
}{\endlist}
\makeatother

\makeatletter
\newcommand{\reference@starsection}[1]{%
  \reference@section*{#1}\sectionmark{#1}}
\AtBeginDocument{%
  \let\reference@section\section
  \renewcommand{\section}{%
    \@ifstar{\reference@starsection}{\reference@section}}}

\renewcommand{\tableofcontents}{%
  \ruledheading{\contentsname}\sectionmark{\contentsname}%
  \begingroup\fontsize{9}{11}\selectfont
  \hypersetup{linktoc=page}\@starttoc{toc}\endgroup
  \par\addvspace{12pt}}
\renewcommand{\l@section}[2]{%
  \ifnum\c@tocdepth>\z@
    \addpenalty{-\@highpenalty}\vskip3pt
    \@dottedtocline{1}{0pt}{1.6em}{\sffamily\bfseries #1}{\sffamily\bfseries #2}%
  \fi}
\makeatother

\begin{document}
\sectionmark{Abstract}
\maketitle

\begin{abstract}

In algebraic topology, the \textit{Peterson hit problem} seeks minimal homogeneous generators of polynomial algebras as modules over the mod-two Steenrod algebra \(\A\) and remains open in general for five or more variables. Singer's algebraic transfer maps the graded dual of the general linear invariants in the polynomial indecomposables to the cohomology of \(\A\), providing a useful tool for describing these groups, and Singer conjectured that this transfer is injective. A standard approach to both problems uses Kameko's squaring operation, which induces degree-reducing isomorphisms whenever a classical numerical condition holds, leaving behind a sparser set of residual boundary degrees. In this paper, we combine an asymptotic density analysis of this reduction mechanism with explicit calculations in residual degrees. First, for each fixed rank \(k\geq 1\), we determine the asymptotic distribution of degrees in which the polynomial indecomposables are nonzero and Kameko's numerical isomorphism criterion holds. Both counting functions have leading term \((\log_2 N)^k/k!\), and the proportion of nonzero degrees outside the criterion is \(k/\log_2 N + O_k((\log N)^{-2})\). Every fixed number of successive Kameko isomorphisms is available on a subset of relative density one in the Peterson--Wood range, reducing the transfer domains to residual degrees. Second, for selected families of residual degrees, where additional invariant and lambda-algebra calculations are required, we carry out explicit computations in ranks four and six. In particular, computations in rank four, combined with our previous work in [\textit{Proc. Roy. Soc. Edinburgh Sect. A} \textbf{153}, 1529--1542 (2023)], completely verify Singer's injectivity conjecture in this case. For the sixth transfer, we give explicit calculations in homology degrees \(17\) and \(40\) and show that it is an isomorphism in bidegree \((6,23)\), whereas in bidegree \((6,46)\) it is neither injective nor surjective. As a result, the degree-\(40\) calculation gives a second counterexample to Singer's injectivity conjecture.
\end{abstract}
\abstractmetadata

\tableofcontents

\section{Introduction}\label{s11}

Throughout, \(\F=\mathbb Z/2\) denotes the field with two elements. The mod-two Steenrod algebra \(\A\) enters stable homotopy theory through the Adams spectral sequence, whose \(E_2\)-term is $E_2^{s,t}\cong \Ext_{\A}^{s,t}:=\Ext_{\A}^{s,t}(\F,\F),$ and which furnishes the first systematic algebraic approximation to the stable homotopy groups of spheres \cite{Adams1958,BCKQRS}. The difficulty of computing these groups is already present in the algebra itself: \(\A\) is noncommutative, its multiplication is governed by the Adem relations \cite{Adem1952}, and its actions are subject to instability. The lambda algebra, the dual Steenrod algebra, and the derived functors of destabilization provide complementary algebraic models for organizing these computations \cite{BCKQRS,Milnor,Margolis,LZ}.

A closely related algebraic problem is the classical \textit{Peterson hit problem} \cite{Peterson,Wood,Walker-Wood}. Let \(P_k=\F[x_1,\ldots,x_k]\) be the graded polynomial algebra with \(|x_i|=1\), equipped with its standard unstable \(\A\)-algebra structure. For each \(n\geq0\), let \((P_k)_n\) denote the \(\F\)-vector space of homogeneous polynomials of total degree \(n\), so that $P_k=\bigoplus_{n\geq0}(P_k)_n.$ The Steenrod action is determined by $\Sq^j(x_i^a)=\binom{a}{j}x_i^{a+j}$ and the Cartan formula. Let $\A^+=\bigoplus_{d>0}\A^d$ denote the augmentation ideal of \(\A\), namely the direct sum of its positive-degree components. Thus \(\A^+P_k\) is the graded subspace spanned by all elements \(\Sq^j(f)\) with \(j>0\) and \(f\in P_k\). The \textit{Peterson quotient}
\[
QP_k=\F\otimes_{\A}P_k=P_k/\A^+P_k
\]
inherits the grading of \(P_k\); its degree-\(n\) component is
\[
(QP_k)_n=(P_k)_n/(\A^+P_k)_n,
\qquad
(\A^+P_k)_n=\A^+P_k\cap(P_k)_n.
\]
This component records the degree-\(n\) polynomial classes that are not obtained by positive Steenrod operations. Accordingly, a basis of \((QP_k)_n\) determines the number of degree-\(n\) elements in a minimal homogeneous generating set of \(P_k\) as a left \(\A\)-module. The work of Peterson, Wood, Kameko, Singer, Walker--Wood, Nam, and Sum shows that the structure of this quotient is governed by binary arithmetic, minimal spikes, weight filtrations, and modular invariant theory \cite{Peterson,Wood,Kameko,Singer2,Walker-Wood,Nam,Sum,Sum2}.

Singer's algebraic transfer \cite{Singer} is the dual homological construction associated with the hit problem. Let \(P_k^\vee=\bigoplus_{n\geq0}\Hom_{\F}((P_k)_n,\F)\), written in the divided-power basis \(a_1^{(i_1)}\cdots a_k^{(i_k)}\), and let
\[
\mathscr D_k
=
\{\theta\in P_k^\vee:\Sq_*^i(\theta)=0\text{ for all }i>0\}
\cong\bigoplus_{n\geq0}\Hom_{\F}((QP_k)_n,\F).
\]
The natural action of the general linear group \(\GL_k=\GL(k,\F)\) on \(P_k\) commutes with the Steenrod action and therefore induces actions on \(QP_k\) and \(\mathscr D_k\). For every integer \(n\geq0\), define the degree-\(n\) transfer domain by
\begin{equation}\label{eq:transfer-domain}
\T_{k,n}
=
\Hom_{\F}\bigl(((QP_k)_n)^{\GL_k},\F\bigr)
\cong
(\F\otimes_{\GL_k}\mathscr D_k)_n.
\end{equation}
The isomorphism follows from finite-dimensional duality in each degree.
The \(k\)-fold stable transfer $B\bigl((\F)^{\oplus k}\bigr)_+\longrightarrow \mathbb S^0$ is the Becker--Gottlieb transfer associated with the inclusion \(1\longrightarrow(\F)^{\oplus k}\). Singer \cite{Singer} constructed its algebraic analogue
\[
\Tr_k:\T_{k,n}\longrightarrow\Ext_{\A}^{k,k+n},
\]
where \((\mathscr D_k)_n\cong
\Ext_{\A}^{0,n}(P_k,\F)\).
This map models the stable transfer on the Adams \(E_2\)-term. Singer proved that \(\Tr_k\) is an isomorphism for \(k=1,2\), and Boardman proved the same assertion for \(k=3\) \cite{Singer,Boardman}. Singer also showed that the fifth transfer is not surjective. The classical injectivity assertion is traditionally formulated as the following historical conjecture.

\begin{conjecture}[Singer's historical injectivity conjecture]\label{gtSi}
For every \(k\geq 1\), the algebraic transfer \(\Tr_k\) is one-to-one.
\end{conjecture}

Known detection results for the fourth transfer are developed in \cite{Ha,Nam2,Hung2}, while failures of detection are studied in \cite{BHH}. Further computations of the transfer are given in \cite{Sum1}.

The Lannes--Zarati theory supplies the unstable-algebraic context for the transfer. Derived destabilization relates \(\Ext_{\A}\)-groups to functors on unstable modules, and the Lannes--Zarati homomorphisms connect Adams \(E_2\)-classes with unstable algebra. The reductions developed below are formulated within this established framework, with the comparison maps normalized according to the suspension conventions of \cite{LZ,CHL,CHL2,Hung0,Hung1}.

Kameko's operation \cite{Kameko} provides the degree reduction used in the transfer-domain calculations. Define
\[
\Phi_k:P_k\longrightarrow P_k,
\qquad
\Phi_k(f)=x_1x_2\cdots x_k f^2,
\]
and define the contraction \(\varphi_k:P_k\to P_k\) by
\[
\varphi_k(x_1^{a_1}\cdots x_k^{a_k})
=
\begin{cases}
x_1^{(a_1-1)/2}\cdots x_k^{(a_k-1)/2},&
a_1,\ldots,a_k\text{ all odd},\\
0,&\text{otherwise}.
\end{cases}
\]
Then \(\varphi_k\Phi_k=\id\). The Lucas congruence \cite{Lucas1878,Fine1947} and the Cartan formula \cite{Cartan1955,Steenrod} give
\[
\varphi_k\Sq^{2h}=\Sq^h\varphi_k,
\qquad
\varphi_k\Sq^{2h+1}=0.
\]
Consequently, \(\varphi_k(\A^+P_k)\subseteq\A^+P_k\), and \(\varphi_k\) induces Kameko's homomorphism
\[
\kappa_{k,n}:(QP_k)_n\longrightarrow(QP_k)_{(n-k)/2}
\]
whenever \(n\geq k\) and \(n\equiv k\pmod2\). The contraction \(\varphi_k\) is \(\GL_k\)-equivariant, and hence so is \(\kappa_{k,n}\); see \cite[Proposition~6.5.2]{Walker-Wood}.

Throughout this paper,
\(\alpha(n)\) denotes the number of nonzero binary digits of the
nonnegative integer \(n\). Following
\cite[Definition~2.4.2 and Proposition~2.4.4]{Walker-Wood}, set
\[
 \mu(0)=0,\qquad
 \mu(n)=\min\left\{r\geq1:
 n=\sum_{i=1}^{r}(2^{d_i}-1),\ d_i\geq1\right\}
 \quad(n>0).
\]
The equivalent formula
\begin{equation}\label{eq:mu-binary-criterion}
 \mu(n)=\min\{r\geq0:\alpha(n+r)\leq r\},\qquad
 \mu(n)\leq k\ \Longleftrightarrow\ \alpha(n+k)\leq k
\end{equation}
is \cite[Proposition~2.4.4]{Walker-Wood}. In particular,
\(\mu(n)\equiv n\pmod2\). Every positive integer has a unique
expression
\begin{equation}\label{eq:ordered-minimal-spike}
 n=\sum_{i=1}^{\mu(n)}(2^{d_i}-1)
\end{equation}
in which the exponents are positive, strictly decreasing except that the
last two may coincide. This is the minimal spike partition of
\cite[Theorem~5.4.2 and Definition~5.4.3]{Walker-Wood}. A partition of
length one is subject only to the condition \(d_1>0\).

The Kameko--Wood--Sum reduction theorem is used in the following form \cite{Kameko,Wood,Singer2,Sum2,Walker-Wood}.

\begin{theorem}[Kameko--Wood--Sum reduction]\label{dlWK}
Let \(m\geq0\) and put \(n=2m+k\). The contraction \(\varphi_k\) induces an epimorphism of \(\F\GL_k\)-modules $\kappa_{k,n}:(QP_k)_n\longrightarrow(QP_k)_m.$

If \(\mu(n) > k\), then $(QP_k)_n = 0.$ If \(\mu(n)=k\), equivalently if \(n\) has a minimal-spike expansion
\[
n=(2^{d_1}-1)+\cdots+(2^{d_k}-1),
\qquad
d_1>\cdots>d_{k-1}\geq d_k>0,
\]
then \(\kappa_{k,n}\) is an isomorphism of \(\F\GL_k\)-modules.
\end{theorem}

For \(n\geq k\) with \(n\equiv k\pmod2\), set
\[
\K_{k,n}=\ker(\kappa_{k,n}).
\]

\begin{remark}[Equivariant transfer-domain reduction]\label{rem:transfer-reduction}
The classical surjectivity of \(\kappa_{k,n}\) and its isomorphism criterion under the spike condition \(\mu(n)=k\) can be organized into an exact sequence that controls the transfer domain. Since \(\kappa_{k,n}\) is a homomorphism of \(\F\GL_k\)-modules, there is a short exact sequence
\[
0\longrightarrow \K_{k,n}\longrightarrow (QP_k)_n
\xrightarrow{\ \kappa_{k,n}\ }
(QP_k)_{(n-k)/2}\longrightarrow0.
\]
Dualizing over \(\F\) and applying the right-exact coinvariant functor \(\F\otimes_{\GL_k}(-)\), together with the finite-dimensional duality
\[
\F\otimes_{\GL_k}M^\vee
\cong
\Hom_{\F}(M^{\GL_k},\F),
\]
gives the right-exact sequence
\[
\T_{k,(n-k)/2}
\longrightarrow
\T_{k,n}
\longrightarrow
\F\otimes_{\GL_k}\K_{k,n}^{\vee}
\longrightarrow0.
\]
Dimension subadditivity therefore yields
\[
\dim_{\F}\T_{k,n}
\leq
\dim_{\F}\T_{k,(n-k)/2}
+
\dim_{\F}(\F\otimes_{\GL_k}\K_{k,n}^{\vee}).
\]
This is the transfer-domain reduction used in the asymptotic analysis. In particular, if \(\mu(n)=k\), then Theorem~\ref{dlWK} gives \(\K_{k,n}=0\) and hence the canonical identification
\[
\T_{k,n}\cong\T_{k,(n-k)/2}.
\]
\end{remark}

The Kameko isomorphism occurs far beyond sparse exponential families. By Theorem \ref{dlWK},
\begin{equation}\label{eq:peterson-wood-nonvanishing}
 (QP_k)_n\neq0\quad\Longleftrightarrow\quad\mu(n)\leq k.
\end{equation}
We use the
notation
\[
\begin{aligned}
 \mathcal B_k&=\{n\geq0:\mu(n)\leq k\},\qquad
 \mathcal G_k=\{n\geq0:\mu(n)=k\},\\
 \mathcal E_k&=\mathcal B_k\setminus\mathcal G_k=\mathcal B_{k-1}
 \quad(k\geq1),
\end{aligned}
\]
where \(\mathcal B_0=\{0\}\). Relative density below always means
density with respect to \(\mathcal B_k\).

\medskip

The following theorem, which is our first main result and is proved in Section~\ref{sec:generic-density}, shows that \(\mathcal{G}_k\) dominates this range asymptotically.

\begin{theorem}\label{thm:generic-density}
For every fixed integer \(k\geq1\), as \(N\to\infty\),
\[
 |\mathcal B_k\cap[0,N)|=
 \frac{(\log_2N)^k}{k!}+O_k((\log N)^{k-1}),
\]
\[
 |\mathcal G_k\cap[0,N)|=
 \frac{(\log_2N)^k}{k!}+O_k((\log N)^{k-1}).
\]
In particular,
\[
 \lim_{N\to\infty}
 \frac{|\mathcal G_k\cap[0,N)|}{|\mathcal B_k\cap[0,N)|}=1.
\]
Every \(n\in\mathcal G_k\) satisfies \(n\geq k\) and
\(n\equiv k\pmod2\), and the map
\[
 \kappa_{k,n}:(QP_k)_n\longrightarrow(QP_k)_{(n-k)/2}
\]
is an isomorphism of \(\F\GL_k\)-modules.
Consequently \(\K_{k,n}=0\), and this isomorphism induces
\(\T_{k,(n-k)/2}\cong\T_{k,n}\).
\end{theorem}

Theorem~\ref{thm:generic-density} identifies the quantitative boundary between generic Kameko reduction and residual invariant theory. For fixed \(k\), the Peterson--Wood range \(\mathcal B_k=\{\mu\leq k\}\) has ordinary natural density zero among the nonnegative integers, but its internal stratification has a precise asymptotic form. The top stratum \(\mathcal G_k=\{\mu=k\}\) has leading order \((\log_2N)^k/k!\), whereas the residual stratum \(\mathcal E_k=\{\mu<k\}\) has strictly smaller logarithmic order. Thus the density is relative to the Peterson--Wood range, and the conclusion concerns the Kameko kernel and preservation of the transfer domain. Specifically, the degrees \(n\in\mathcal G_k\) form a Peterson-relative density-one subset of \(\mathcal B_k\); in these degrees \(\K_{k,n}=0\), and \(\T_{k,n}\) is canonically identified with the reduced transfer domain.

This result leads to two further questions: the rate at which the relative density converges to one and the persistence of the reduction under a fixed number of iterations. The following corollary, also proved in Section~\ref{sec:generic-density}, gives the sharp first-order exceptional proportion and shows that every fixed finite sequence of Kameko contractions is valid on a Peterson-relative density-one subset.

For a fixed integer \(j\geq1\), define \(\mathcal G_k^{[j]}\) to
consist of those \(n\in\mathcal B_k\) for which the recursively
defined integers
\[
 n^{(0)}=n,\qquad n^{(r+1)}=(n^{(r)}-k)/2
\]
are nonnegative for \(0\leq r\leq j\) and satisfy
\(\mu(n^{(r)})=k\) for \(0\leq r<j\).

\begin{corollary}\label{cor:sharp-iterated-density}
For every fixed integer \(k\geq1\),
\[
 \frac{|\mathcal E_k\cap[0,N)|}{|\mathcal B_k\cap[0,N)|}
 =\frac{k}{\log_2N}+O_k((\log N)^{-2})
 \qquad(N\to\infty).
\]
Consequently,
\[
 \frac{|\mathcal G_k\cap[0,N)|}{|\mathcal B_k\cap[0,N)|}
 =1-\frac{k}{\log_2N}+O_k((\log N)^{-2}).
\]
For every fixed integer \(j\geq1\),
\[
 \mathcal G_k^{[j]}=
 \left\{2^{j-1}m+k(2^{j-1}-1):m\in\mathcal G_k\right\},
\]
and
\[
 |\mathcal G_k^{[j]}\cap[0,N)|=
 \frac{(\log_2N)^k}{k!}+O_{k,j}((\log N)^{k-1}).
\]
Hence \(\mathcal G_k^{[j]}\) has relative density one in
\(\mathcal B_k\). For every \(n\in\mathcal G_k^{[j]}\), the first
\(j\) iterated Kameko homomorphisms are isomorphisms of
\(\F\GL_k\)-modules.
\end{corollary}

Together, Theorem~\ref{thm:generic-density} and Corollary~\ref{cor:sharp-iterated-density} show that successive Kameko contractions remove generic binary layers until the degree reaches the exceptional locus \(\mathcal E_k\), where direct invariant analysis is required. Section~\ref{sec:generic-density} specializes this transfer-domain reduction to ranks \(4\) and \(6\), with residual degrees in the relative-density-zero loci \(\{\mu(n)<4\}\) and \(\{\mu(n)<6\}\). Determining the transfer images requires the additional calculations described below.

We then evaluate explicit families in ranks \(4\) and \(6\). These calculations resolve the boundary degrees reached after the formal Kameko reductions and complete the corresponding transfer analyses. Their role is complementary to the asymptotic theorem: the density argument quantifies the size of the residual locus, while the invariant computations determine the transfer domain in the selected boundary degrees.

\medskip

$\bullet$ In rank \(4\), for each integer \(r\geq1\), consider the two families
of degrees
\[
n_r^{(5)}=5\cdot2^r-2,
\qquad
n_r^{(17)}=17\cdot2^r-2.
\]
The \(\mu\)-invariant satisfies
\[
\mu(n_r^{(5)})=\mu(n_r^{(17)})=2.
\]  
The dimensions of the relevant indecomposable modules are supplied by the four-variable hit-problem results in \cite{Sum0}. The complete invariant computations and the proof of the following theorem, which is our second main result, are given in the companion preprint \cite{Phuc2026}.

\begin{theorem}\label{dlc1}
The fourth algebraic transfer is an isomorphism in bidegrees \((4,2+5\cdot2^r)\) and \((4,2+17\cdot2^r)\) for every \(r>0\). Moreover, if
\[
n_{r,s,u}=2^{r+s+u}+2^{r+s}+2^s-3,
\]
where \(r,s,u\) are positive integers, then
\[
\Tr_4:\T_{4,n_{r,s,u}}\longrightarrow \Ext_{\A}^{4,4+n_{r,s,u}}
\]
is an isomorphism.
\end{theorem}

For integers \(s,t\geq1\), define the two degree families
\[
 \begin{aligned}
  n_{\mathrm{II}}(s,t)&=2^{s+t+1}+2^{s+1}-3,\\
  n_{\mathrm{III}}(s,t)&=2^{s+t}+2^s-2.
 \end{aligned}
\]
The second
contains the first two families in Theorem~\ref{dlc1}, since
\[
 n_{\mathrm{III}}(r,2)=n_r^{(5)},
 \qquad
 n_{\mathrm{III}}(r,4)=n_r^{(17)}
 \qquad(r\geq1).
\]
Thus the specializations \((s,t)=(r,2)\) and \((s,t)=(r,4)\)
are already covered by Theorem~\ref{dlc1}. We use the standard
classes \(h_i\in\Ext_{\A}^{1,2^i}\) and
\(D_3(2)\in\Ext_{\A}^{4,260}\), with the notation of \cite{Lin0};
\(\overline{D_3(2)}\) denotes the class of \(D_3(2)\) modulo
the transfer image. The following theorem, which is our third main result, covers the prescribed parameter ranges.

\begin{theorem}\label{thm:additional-rank4}
Let \(s,t\geq1\) be integers. If
\(n=n_{\mathrm{II}}(s,t)\) with \(t\ne3\), or if
\(n=n_{\mathrm{III}}(s,t)\) with \(t\notin\{2,3,4\}\), then
\[
 \Tr_4:\T_{4,n}
 \longrightarrow\Ext_{\A}^{4,4+n}
\]
is injective. It is an isomorphism in every such degree other than
\(n=256\). For \(n=256=n_{\mathrm{III}}(1,7)\), one has
\[
 \begin{gathered}
  \dim_{\F}\T_{4,256}=1,\\
  \im\Tr_4=\F\{h_1^2h_7^2\},\qquad
  \coker\Tr_4=\F\{\overline{D_3(2)}\}.
 \end{gathered}
\]
\end{theorem}

\begin{remark}
The isomorphism assertion for the first degree family was stated in
\cite[Theorem~1.3, p.~435]{Phuc2024}. For the second family,
\cite[Theorem~1.4, p.~435]{Phuc2024} stated injectivity with failure
of surjectivity at \((s,t)=(1,7)\) and an isomorphism for
\(t\notin\{2,3,4,7\}\); the cases \(s\geq2\), \(t=7\)
were omitted from that theorem. The target and transfer image in
degree \(256\) were already described on p.~446 of \cite{Phuc2024}. However,
several errors were discovered in the manual calculations for certain
results in \cite{Phuc2024}, and the article \cite{Phuc2024} has
consequently been retracted by the author (the formal retraction notice
will be published by the journal in due course). Therefore,
Theorem~\ref{thm:additional-rank4}, together with the calculations
in \cite{Phuc3-1} and the notation correspondence in
Section~\ref{s33}, supplies a replacement proof for the results of
\cite{Phuc2024} for all the stated parameters, including \(s\geq2\), \(t=7\).
\end{remark}

The complete proof of Theorem~\ref{thm:additional-rank4} is
supplied by the companion preprint \cite{Phuc3-1}. The correspondence
of its degree variables, transfer domain, and transfer map with
those used here is given in Section~\ref{s33}. Thus, the explicit proofs of Theorems~\ref{dlc1} and~\ref{thm:additional-rank4}, combined with our previous work in \cite{Phuc, Phuc2026-2}, completely verify Singer's Conjecture~\ref{gtSi} in rank four.

\medskip

$\bullet$ Turning to rank \(6\), the topological motivation is the nonzero class
\[
h_5Ph_1\in\Ext_{\A}^{6,46},
\]
where \(P\) is the Adams periodicity operator. Its classical square is
\[
\Sq^0(h_5Ph_1)=h_2h_6g_1,
\]
and this relation connects the detection problem to Hung's conjecture \cite{Hung1} concerning the nonzero class \(h_6g_1\in\Ext_{\A}^{5,*}\); see Remark~\ref{remH}. Singer showed that every class in the \(\Sq^0\)-family \(\{h_i:i\geq0\}\) is detected by \(\Tr_1\), whereas the indecomposable class \(Ph_1\) is not detected by \(\Tr_5\) \cite{Singer}. The corresponding question is whether \(\Tr_6\) detects the \(\Sq^0\)-family generated by \(h_5Ph_1\). In the present work, we establish a nonzero kernel
for \(\Tr_6\) in bidegree \((6,46)\), and therefore disprove
Conjecture~\ref{gtSi} in that bidegree. The same calculation also
shows that \(h_5Ph_1\notin\im(\Tr_6)\).

To place this detection result within the Kameko reduction, consider the degrees
\[
n_s=23\cdot2^s-6,
\qquad s\geq0.
\]
Their \(\mu\)-values are
\[
\begin{aligned}
\mu(n_0)&=\mu(17)=3,\qquad
\mu(n_1)=\mu(40)=4,\\
\mu(n_2)&=\mu(86)=4,\qquad
\mu(n_s)=6\quad(s\geq3).
\end{aligned}
\]
For every \(s\geq3\), repeated Kameko isomorphisms reduce the transfer domain in degree \(n_s\) to the domain in degree \(86\). Thus \(17\), \(40\), and \(86\) are the residual boundary degrees for this family. The explicit computations below resolve degrees \(17\) and \(40\). The same algorithm applies in degree \(86\), but its complete execution requires substantially greater runtime; the full degree-\(86\) calculation is reserved for a subsequent study.

Now, in degree \(17\), we obtain the following technical theorem, which is the fourth main result of this paper.

\begin{theorem}\label{dlc2}
The sixth algebraic transfer
\[
\Tr_6:\T_{6,17}
\longrightarrow
\Ext_{\A}^{6,6+17} = \Ext_{\A}^{6,23}
\]
is an isomorphism. Consequently, Singer's Conjecture \ref{gtSi} holds in bidegree $(6, 23).$
\end{theorem}

The computations of Bruner, Chen, and Lin give \cite{Bruner,Chen2,Lin}
\[
\Ext_{\A}^{6,23}
=
\F\cdot h_0h_2d_0,
\qquad
h_0h_2d_0=h_0^2e_0\neq0.
\]
Since \(h_0\in\im(\Tr_1)\) and \(d_0,e_0\in\im(\Tr_4)\) \cite{Ha,Singer}, and since the total transfer
\[
\Tr_*:
\bigoplus_{k\geq1,\ n\geq0}\T_{k,n}
\longrightarrow
\bigoplus_{k\geq1,\ n\geq0}\Ext_{\A}^{k,k+n}
\]
respects the external products, it follows that \(h_0^2e_0\in\im(\Tr_6)\). Therefore, the proof of Theorem~\ref{dlc2} reduces to establishing
\[
\dim_{\F}\T_{6,17}=1.
\]

Finally, in degree \(40\), we establish the following theorem, which is our fifth main result.

\begin{theorem}\label{dlc3}
The sixth algebraic transfer
\[
\Tr_6:\T_{6,40}
\longrightarrow
\Ext_{\A}^{6,6+40}=\Ext_{\A}^{6,46}
\]
is neither injective nor surjective. Consequently, Singer's Conjecture \ref{gtSi} fails in bidegree $(6, 46)$.
\end{theorem}

\begin{remark}
Theorem \ref{dlc3} provides a second counterexample to Singer's Conjecture \ref{gtSi}. The first counterexample is established in our previous preprint \cite{Phuc2026-new}, where we disprove this conjecture in bidegree $(6, 42)$.  Note also that, in a recent preprint \cite{Sumconj}, Nguyen Sum presented a purported counterexample to Conjecture~\ref{gtSi} in bidegree $(5, 113)$. However, in \cite{Phucconj}, we demonstrated that Sum's counterexample is false.
\end{remark}

\begin{remark}\label{remH}

The homotopical consequence concerns the \(\Sq^0\)-family generated by \(h_5Ph_1\). The computations of \cite{Bruner,Chen2,Lin} give the nonzero classes
\[
\Ext_{\A}^{6,46}
=
\F\cdot
(h_5Ph_1,\ h_0^2f_1=h_0h_3p_0=h_1^2e_1=h_1h_3d_1)
\]
and
\[
\Ext_{\A}^{6,92}
=
\F\cdot
(h_2h_6g_1,\ h_1^2f_2=h_1h_4p_1=h_2^2e_2=h_2h_4d_2),
\]
where \(g_1\in\Ext_{\A}^{4,24}\), and \(h_5Ph_1\), \(h_2h_6g_1\), \(h_0^2f_1\), and \(h_1^2f_2\) are nonzero decomposable elements. In the basis table of \cite{Lin}, the two displayed components have basis identifiers \(230,231\) and \(1035,1036\), respectively; the generator denoted by \(g_1\) here is denoted by \(g\) in that table. The product relations in the displays agree with the accompanying relation table. The proof of Theorem~\ref{dlc3} shows that, in bidegree $(6,46)$,
\[
 \im(\Tr_6)=\langle h_0h_3p_0\rangle,
 \qquad
 h_5Ph_1\notin\im(\Tr_6).
\]
Compatibility of the algebraic transfer with the classical operation
$\Sq^0$ \cite{Minami,ChonThesis} preserves detection, but does not
by itself preserve non-detection. Thus the identity
\[
 \Sq^0(h_5Ph_1)=h_2h_6g_1
\]
does not allow the degree-$40$ calculation to decide whether
$h_2h_6g_1$ belongs to the image of the sixth transfer in bidegree
$(6,92)$. Such a conclusion requires additional information about
the transfer domain in homology degree $86$ and the transfer on
that domain. On the other hand, compatibility does imply
\[
 h_1h_4p_1=h_1^2f_2
   =\Sq^0(h_0h_3p_0)
   \in\im(\Tr_6)
 \qquad\text{in bidegree }(6,92).
\]

In \cite{Hung1}, Hung conjectured that
\[
 h_6g_1\in\im(\Tr_5).
\]
Since $h_2\in\im(\Tr_1)$ \cite{Singer}, the
multiplicativity of the total transfer gives the conditional implication
\[
 h_6g_1\in\im(\Tr_5)
 \quad\Longrightarrow\quad
 h_2h_6g_1\in\im(\Tr_6),
\]
where the conclusion lies in bidegree $(6,92)$. Indeed, if $u$ and $v$
are transfer-domain classes satisfying
$\Tr_1(u)=h_2$ and $\Tr_5(v)=h_6g_1$, respectively, then
\[
 \Tr_6(uv)=\Tr_1(u)\Tr_5(v)=h_2h_6g_1.
\]

This conditional detection is compatible with the non-detection of
$h_5Ph_1$ in bidegree $(6,46)$ established in the proof of
Theorem~\ref{dlc3}. As explained above, compatibility with $\Sq^0$
does not allow non-detection to be propagated from a class to its
classical square. In particular, the identity
\[
 \Sq^0(h_5Ph_1)=h_2h_6g_1
\]
does not turn the degree-$40$ calculation into a non-detection result
in homology degree $86$. Thus the present calculation neither proves
nor disproves Hung's conjecture \cite{Hung1}. A separate proof that
$h_2h_6g_1\notin\im(\Tr_6)$ in bidegree $(6,92)$ would,
by the conditional implication above, imply
$h_6g_1\notin\im(\Tr_5)$, but such a proof is not
provided by the degree-$40$ calculation.

The indecomposable element \(p_0\) occurs in the relation \(h_0^2f_1=h_0h_3p_0\). Every element in the \(\Sq^0\)-family \(\{p_i\}_{i\geq0}\) lies in the image of \(\Tr_4\). Hung and Quynh announced this result in \cite{Hung2} using the compatibility of the algebraic transfer with the classical operation \(\Sq^0\); their published announcement did not include a detailed proof with an explicit formula. Chon and Ha \cite{CHL2} subsequently established the result by means of the May spectral sequence and the representation of the transfer on its \(E_2\)-term. A constructive proof is given in our recent preprint \cite{Phuc2025}, where an explicit polynomial representative of a preimage of \(p_0\) is determined through the lambda algebra.

\end{remark}

The paper is organized as follows. Section~\ref{sec:generic-density}
proves Theorem~\ref{thm:generic-density} and the associated
iterated-density results, including the sharp exceptional proportion
within the Peterson--Wood range. Section~\ref{s22} reviews the
computational foundations for the Peterson quotient, the lambda
algebra, and Singer's transfer. Section~\ref{s33} gives the precise
companion-preprint references for the proofs of
Theorems~\ref{dlc1} and~\ref{thm:additional-rank4}, and presents
the complete calculations proving Theorems~\ref{dlc2}
and~\ref{dlc3}. Finally, Section~\ref{s4} contains the computational appendix
and records the exact verification of the quotient projections,
invariant spaces, primitive pairings, and lambda-algebra identities,
with the archived implementations and coefficient data identified
explicitly.

\section{The distribution of degrees admitting Kameko isomorphisms}
\label{sec:generic-density}

In this section we prove Theorem~\ref{thm:generic-density} and
Corollary~\ref{cor:sharp-iterated-density}. The binary criterion
\eqref{eq:mu-binary-criterion} converts the count of degrees with
nonzero indecomposables into a count of integers with a bounded
number of nonzero binary digits. We then apply Kameko's isomorphism
theorem to the degrees with \(\mu(n)=k\). All statements of relative density refer to \(\mathcal B_k\). Remark~\ref{rem:terminal-degree-computations}
interprets the estimates in computations over a range of degrees.
Example~\ref{ex:rank-four-density} gives exact
counts in rank four and three successive degree reductions.

The following elementary count supplies the common input to these
two results.

\begin{lemma}\label{lem:binary-layer-count-strong}
Let \(h\) be a fixed nonnegative integer, and put
\[
 A_h(N)=\{m\in\mathbb Z:0\leq m<N,\ \alpha(m)\leq h\}.
\]
For \(h\geq1\),
\[
 |A_h(N)|=\frac{(\log_2N)^h}{h!}
             +O_h((\log N)^{h-1})
 \qquad(N\to\infty).
\]
For \(h=0\), one has \(|A_0(N)|=1\) whenever \(N\geq1\).
\end{lemma}

\begin{proof}
Let \(L=\lfloor\log_2N\rfloor\), so
\(2^L\leq N<2^{L+1}\). An integer less than \(2^L\) has precisely
\(i\) nonzero binary digits in \(\binom Li\) cases. Therefore
\[
 \sum_{i=0}^{h}\binom Li
 \leq |A_h(N)|
 \leq \sum_{i=0}^{h}\binom{L+1}{i},
\]
where \(\binom Li=0\) for \(i>L\). For fixed \(h\geq1\), the
identity
\[
 \binom Lh=\frac{L(L-1)\cdots(L-h+1)}{h!}
          =\frac{L^h}{h!}+O_h(L^{h-1})
\]
and the estimates \(\binom Li=O_h(L^{h-1})\) for \(i<h\) show
that both bounds equal \(L^h/h!+O_h(L^{h-1})\). Since
\(L=\log_2N+O(1)\), the first assertion follows. Finally,
\(\alpha(m)=0\) holds precisely when \(m=0\), proving the
assertion for \(h=0\).
\end{proof}

We are now ready to prove Theorem~\ref{thm:generic-density}.

\begin{proof}[Proof of Theorem~\ref{thm:generic-density}]
By \eqref{eq:mu-binary-criterion}, translation by \(k\) gives a
bijection
\[
 \mathcal B_k\cap[0,N)
 \longrightarrow
 \{m\in\mathbb Z:k\leq m<N+k,\ \alpha(m)\leq k\}.
\]
All \(k\) integers \(0,\ldots,k-1\) have at most \(k\) nonzero
binary digits. Consequently,
\begin{equation}\label{eq:exact-degree-count}
 |\mathcal B_k\cap[0,N)|=|A_k(N+k)|-k.
\end{equation}
Lemma~\ref{lem:binary-layer-count-strong} and
\(\log_2(N+k)=\log_2N+O_k(N^{-1})\) give
\[
 |\mathcal B_k\cap[0,N)|=
 \frac{(\log_2N)^k}{k!}+O_k((\log N)^{k-1}).
\]
Because \(\mathcal E_k=\mathcal B_{k-1}\), the same estimate in
rank \(k-1\) gives
\begin{equation}\label{eq:exceptional-degree-count}
 |\mathcal E_k\cap[0,N)|=
 \begin{cases}
 1,&k=1,\\[1mm]
 \displaystyle\frac{(\log_2N)^{k-1}}{(k-1)!}
             +O_k((\log N)^{k-2}),&k\geq2.
 \end{cases}
\end{equation}
Subtracting \eqref{eq:exceptional-degree-count} from
\eqref{eq:exact-degree-count} proves the asserted estimate for
\(\mathcal G_k\). The quotient of the two estimates tends to one,
since their leading terms agree and are positive for sufficiently
large \(N\).

If \(n\in\mathcal G_k\), the definition of \(\mu\) expresses
\(n\) as a sum of exactly \(k\) positive odd integers of the form
\(2^{d_i}-1\). Thus \(n\geq k\) and \(n\equiv k\pmod2\), so
\(m=(n-k)/2\) is a nonnegative integer. Theorem~\ref{dlWK} applies
and proves that \(\kappa_{k,n}\) is an equivariant isomorphism.
Its kernel therefore vanishes. Taking invariants and then duals
gives the stated isomorphism of transfer domains.
\end{proof}

The preceding estimates determine the first-order proportion of
degrees outside \(\mathcal G_k\). The minimal spike partition also
gives an exact description of the degrees permitting any prescribed
number of successive applications of Theorem~\ref{dlWK}. We use
these observations to prove Corollary~\ref{cor:sharp-iterated-density}.

\begin{proof}[Proof of Corollary~\ref{cor:sharp-iterated-density}]
Put \(L=\log_2N\). If \(k\geq2\),
Theorem~\ref{thm:generic-density} and
\eqref{eq:exceptional-degree-count} give
\[
 \frac{|\mathcal E_k\cap[0,N)|}{|\mathcal B_k\cap[0,N)|}
 =\frac{L^{k-1}/(k-1)!+O_k(L^{k-2})}
        {L^k/k!+O_k(L^{k-1})}
 =\frac{k}{L}+O_k(L^{-2}).
\]
To justify the last step, divide the numerator by
\(L^{k-1}/(k-1)!\) and the denominator by \(L^k/k!\).
Both resulting factors are \(1+O_k(L^{-1})\), and the reciprocal
of the denominator factor is \(1+O_k(L^{-1})\) for large \(L\).
For \(k=1\), the numerator equals one and the denominator is
\(L+O(1)\), so the same conclusion holds.
The estimate for \(\mathcal G_k\) follows by subtracting this
proportion from one, because
\(\mathcal B_k=\mathcal G_k\sqcup\mathcal E_k\).

Fix \(j\geq1\). By the minimal spike characterization, if
\(\mu(m)=k\), then \(m\) has an ordered minimal spike partition
\(m=\sum_{i=1}^{k}(2^{d_i}-1)\), with positive exponents strictly
decreasing except for a possible equality of the last two.
The expression
\[
 2m+k=\sum_{i=1}^{k}(2^{d_i+1}-1)
\]
has exactly the same ordering property. Hence
\(\mu(2m+k)=k\), as also stated in
\cite[Proposition~5.4.4]{Walker-Wood}. Iterating this implication
shows that, for every \(m\in\mathcal G_k\), the integer
\[
 n=2^{j-1}m+k(2^{j-1}-1)
\]
satisfies \(n^{(j-1)}=m\) and
\(\mu(n^{(r)})=k\) for every \(0\leq r<j\). Each such degree
is at least \(k\), has parity \(k\), and therefore admits the
next nonnegative integral contraction. Thus
\(n\in\mathcal G_k^{[j]}\).

Conversely, if \(n\in\mathcal G_k^{[j]}\), let
\(m=n^{(j-1)}\). Then \(\mu(m)=k\), and reversing the recurrence
\(n^{(r+1)}=(n^{(r)}-k)/2\) yields
\(n=2^{j-1}m+k(2^{j-1}-1)\). This proves the asserted equality
of sets. The affine map in that equality is injective; consequently,
for sufficiently large \(N\),
\[
 |\mathcal G_k^{[j]}\cap[0,N)|
 =\left|\mathcal G_k\cap
       \left[0,\frac{N-k(2^{j-1}-1)}{2^{j-1}}\right)\right|.
\]
The logarithm of the upper endpoint is
\(\log_2N-(j-1)+O_{k,j}(N^{-1})\). Applying
Theorem~\ref{thm:generic-density} proves
\[
 |\mathcal G_k^{[j]}\cap[0,N)|
 =\frac{(\log_2N)^k}{k!}+O_{k,j}((\log N)^{k-1}).
\]
Dividing this expression by the estimate for
\(|\mathcal B_k\cap[0,N)|\) proves the relative-density limit.
Finally, each of the first \(j\) contractions has source degree
with \(\mu=k\), so Theorem~\ref{dlWK} makes each of them an
equivariant isomorphism.
\end{proof}

\begin{remark}
\label{rem:terminal-degree-computations}
Theorem~\ref{thm:generic-density} and
Corollary~\ref{cor:sharp-iterated-density} have the following
computational interpretation.
Suppose one wishes to determine \((QP_k)_n\) for every integer
\(0\leq n<N\), where \(k\geq1\) is fixed and \(N>0\).
By \eqref{eq:peterson-wood-nonvanishing}, only the degrees in
\(\mathcal B_k\cap[0,N)\) have nonzero quotients. For any such
degree, repeatedly replace a current degree \(d\) satisfying
\(\mu(d)=k\) by \((d-k)/2\), using the isomorphism in
Theorem~\ref{dlWK}. Each replacement decreases the nonnegative
integer degree and preserves the nonzero quotient up to isomorphism.
The procedure therefore terminates at a degree \(m\) with
\(0\leq m<N\) and \(\mu(m)<k\). Conversely, every degree in
\(\mathcal E_k\cap[0,N)\) is itself an input at which no
replacement is made. Thus the set of distinct terminal degrees is
exactly \(\mathcal E_k\cap[0,N)\). One may consequently compute
each terminal quotient at most once and retain the result for reuse
through the Kameko isomorphisms.

For fixed \(k\geq2\), formula~\eqref{eq:exceptional-degree-count}
gives
\[
 |\mathcal E_k\cap[0,N)|
 =\frac{(\log_2N)^{k-1}}{(k-1)!}
    +O_k((\log N)^{k-2}).
\]
For \(k=1\), one has \(\mathcal E_1=\{0\}\), so the only
terminal quotient is \((QP_1)_0=\F\). In every fixed rank
\(k\geq1\), Corollary~\ref{cor:sharp-iterated-density} yields
\[
 \frac{|\mathcal B_k\cap[0,N)|}
      {|\mathcal E_k\cap[0,N)|}
 =\frac{\log_2N}{k}+O_k(1)
 \qquad(N\to\infty).
\]
This compares the number of nonvanishing input degrees with the
number of terminal degrees whose results can be retained and reused.
The equivariance of the reductions also identifies the corresponding
transfer domains \(\T_{k,n}\) with those in the terminal degrees.
The estimate counts residual degree problems for this procedure.
\end{remark}

The following example makes both conclusions explicit in rank four.

\begin{example}
\label{ex:rank-four-density}
Let \(k=4\), let \(L\geq4\) be an integer, and put
\(N_L=2^L-4\). Formula~\eqref{eq:exact-degree-count} counts
\(\mathcal B_4\cap[0,N_L)\) by translating to binary integers less
than \(N_L+4=2^L\) and deleting \(0,1,2,3\). For
\(\mathcal E_4=\mathcal B_3\), the translated upper endpoint is
\(N_L+3=2^L-1\). The excluded integer \(2^L-1\) has \(L>3\)
nonzero binary digits, so it would not contribute to the count with
\(\alpha(m)\leq3\). Thus
\[
\begin{aligned}
 |\mathcal B_4\cap[0,N_L)|&=\sum_{i=0}^{4}\binom Li-4,\\
 |\mathcal E_4\cap[0,N_L)|&=\sum_{i=0}^{3}\binom Li-3,\\
 |\mathcal G_4\cap[0,N_L)|&=\binom L4-1.
\end{aligned}
\]
The intervals are half-open: at \(L=4\), the first two counts are
both \(12\), and the third is zero. The first and third counts
have leading term \(L^4/24\), whereas the second has leading term
\(L^3/6\). Since \(\log_2N_L=L+O(2^{-L})\), these formulas give
\[
 \frac{|\mathcal E_4\cap[0,N_L)|}{|\mathcal B_4\cap[0,N_L)|}
 =\frac{4}{L}+O(L^{-2})
 =\frac{4}{\log_2N_L}+O((\log N_L)^{-2}).
\]
Also, \(|\mathcal B_4\cap[0,N_L)|/N_L\to0\). Along these cutoffs,
the proportion of \(\mathcal G_4\) within the nonvanishing degrees
tends to one, while the proportion of nonvanishing degrees among all
degrees tends to zero. This illustrates the relative density in
Theorem~\ref{thm:generic-density}. The following values illustrate
the convergence; the proportions are rounded to five decimal places:
\begingroup
\setlength{\arraycolsep}{6pt}
\[
\begin{array}{c|r r r|c c}
 L&|\mathcal B_4\cap[0,N_L)|&|\mathcal E_4\cap[0,N_L)|
  &|\mathcal G_4\cap[0,N_L)|
  &\dfrac{|\mathcal E_4\cap[0,N_L)|}{|\mathcal B_4\cap[0,N_L)|}
  &4/L\\[2mm] \hline
 8&159&90&69&0.56604&0.50000\\
 16&2\,513&694&1\,819&0.27616&0.25000\\
 32&41\,445&5\,486&35\,959&0.13237&0.12500\\
 64&679\,117&43\,742&635\,375&0.06441&0.06250
\end{array}
\]
\endgroup

The affine description in Corollary~\ref{cor:sharp-iterated-density}
also makes the iterated count exact at these endpoints. Writing its
affine map as \(n+4=2^{j-1}(m+4)\), the inequality \(n<N_L\) is
equivalent to \(m<2^{L-j+1}-4\). Thus, for every integer \(j\geq1\) and
\(L\geq j+3\),
\[
\begin{aligned}
 |\mathcal G_4^{[j]}\cap[0,N_L)|
 &=\left|\mathcal G_4\cap
       [0,2^{L-j+1}-4)\right|\\
 &=\binom{L-j+1}{4}-1.
\end{aligned}
\]
For fixed \(j\), this again has leading term \(L^4/24\).
For example, at \(L=8\), exactly \(34\) and \(14\) of the
\(159\) degrees in \(\mathcal B_4\cap[0,252)\) lie in
\(\mathcal G_4^{[2]}\) and \(\mathcal G_4^{[3]}\), respectively.
One degree in the latter set is \(60\), for which the successive maps
are
\[
 (QP_4)_{60}
 \xrightarrow[\cong]{\ \kappa_{4,60}\ }(QP_4)_{28}
 \xrightarrow[\cong]{\ \kappa_{4,28}\ }(QP_4)_{12}
 \xrightarrow[\cong]{\ \kappa_{4,12}\ }(QP_4)_4.
\]
Indeed, for \(n=12,28,60\), one has \(\alpha(n+4)=1\), whereas
\(\alpha(n+2)=3,4,5\), respectively. The binary criterion
\eqref{eq:mu-binary-criterion}, together with
\(\mu(n)\equiv n\pmod2\), therefore gives \(\mu(n)=4\) in all
three cases. Theorem~\ref{dlWK} makes each displayed map an
\(\F\GL_4\)-module isomorphism and consequently identifies the
corresponding transfer domains. For \(j=3\), the affine
parameter is \(m=12\), since \(60=2^2\cdot12+4(2^2-1)\).
Finally, \(\mu(4)=2\), since \(4=(2^2-1)+(2^1-1)\), so the endpoint lies in \(\mathcal E_4\) and the sufficient numerical criterion ceases to apply there.
\end{example}

The set \(\mathcal E_k\) is defined by the condition \(\mu(n)<k\).
It includes degrees for which \(\kappa_{k,n}\) is not defined:
this homomorphism requires \(n\geq k\) and \(n\equiv k\pmod2\).
Furthermore, the isomorphisms established above concern the
indecomposable modules and the transfer domains. Their existence
does not by itself determine the image or kernel of Singer's
transfer in the corresponding bidegrees.

For \(k=4\) and \(k=6\), the proportion of degrees outside the
sufficient criterion is respectively
\[
 \frac4{\log_2N}+O((\log N)^{-2})
 \quad\text{and}\quad
 \frac6{\log_2N}+O((\log N)^{-2}).
\]
Repeated use of Theorem~\ref{dlWK} reduces every nonzero
indecomposable module to a degree with \(\mu(n)<k\), as recorded
in \cite[Proposition~6.5.6]{Walker-Wood}; the present result counts
the degrees permitting these reductions. Since
\(|\mathcal B_k\cap[0,N)|=O_k((\log N)^k)=o(N)\),
\(\mathcal B_k\) itself has ordinary natural density zero.

\section{Computational foundations for the Peterson quotient and the transfer}\label{s22}

This section recalls the polynomial, divided-power, and lambda-algebra constructions used in the transfer calculations. It introduces monomial quasisymmetric notation for the explicit
polynomial representatives and fixes the notation for the complete proofs of Theorems~\ref{dlc2} and~\ref{dlc3} in Section~\ref{s33} and for the companion treatments of Theorems~\ref{dlc1} and~\ref{thm:additional-rank4}. Additional details can be found in \cite{Hung0, Kameko, Nam, Singer2, Sum, Walker-Wood, Wood}.

\medskip

\textbf{Polynomial generators and weight quotients.}
Steenrod squares are stable cohomology operations with coefficients
in $\F$. Their applications to obstruction theory, the
homotopy type of complexes, and maps between spheres are developed
in \cite{Steenrod,Thomas,Borel}. The calculations of polynomial
generators in \cite{MKR,Ph,Phuc-Sum} provide further instances of
the weight methods used below.

The Steenrod algebra $\mathscr A$ is the graded associative unital
algebra over $\F$ generated by $\Sq^n$, $n\geq1$, subject to
the Adem relations
\[
 \Sq^a\Sq^b=
 \sum_{0\leq c\leq\lfloor a/2\rfloor}
 \binom{b-c-1}{a-2c}\Sq^{a+b-c}\Sq^c,
 \qquad 0<a<2b,
\]
with the zeroth Steenrod square equal to the unit; see \cite{Adem1952}. Binomial coefficients are
reduced modulo two. The squares $\Sq^{2^s}$, $s\geq0$, generate
$\mathscr A$ as an algebra. Indeed, suppose inductively that the
assertion holds for all exponents smaller than $n$. If $n$ is not
a power of two, let $b=2^j<n<2^{j+1}$ and put $a=n-b$. Then
$0<a<b$, and the Adem relation gives
\[
 \Sq^a\Sq^b=\binom{b-1}{a}\Sq^n+
 \sum_{1\leq c\leq\lfloor a/2\rfloor}
 \binom{b-c-1}{a-2c}\Sq^{n-c}\Sq^c.
\]
The binary expansion of $b-1$ consists of $j$ ones. Lucas'
congruence \cite{Lucas1878,Fine1947} therefore implies
$\binom{b-1}{a}=1$ in $\F$, so
\[
 \Sq^n=\Sq^a\Sq^b+
 \sum_{1\leq c\leq\lfloor a/2\rfloor}
 \binom{b-c-1}{a-2c}\Sq^{n-c}\Sq^c.
\]
Every exponent on the right is smaller than $n$, and induction
proves the assertion.

The polynomial algebra $P_k$ carries the unstable action
\[
 \Sq^s(x^m)=\binom ms x^{m+s},
 \qquad m,s\geq0,\quad x\in(P_k)_1,
\]
extended by the Cartan formula. Here $\binom ms=0$ for $s>m$.
A polynomial is hit if it belongs to $\mathscr A^+P_k$.

\begin{definition}\label{ssdt}
For $n\geq0$, define $\alpha_j(n)\in\{0,1\}$ by
$n=\sum_{j\geq0}\alpha_j(n)2^j$. For a monomial
$x=x_1^{a_1}\cdots x_k^{a_k}$, its weight vector and exponent
vector are
\[
 \omega(x)=(\omega_1(x),\omega_2(x),\ldots),\qquad
 \sigma(x)=(a_1,\ldots,a_k),\qquad
 \omega_j(x)=\sum_{i=1}^k\alpha_{j-1}(a_i).
\]
Both types of vector are ordered lexicographically from the left.
\end{definition}

\begin{definition}
Let $\omega=(\omega_1,\omega_2,\ldots)$ be a sequence of
nonnegative integers with finite support, and put
$\deg\omega=\sum_{j\geq1}2^{j-1}\omega_j$. Define $P_k(\omega)$
to be the span of the monomials of degree $\deg\omega$ whose
weight is at most $\omega$, and define $P_k^-(\omega)$ by replacing
this inequality with a strict inequality. For homogeneous
polynomials $f,g$ of the same degree, write
\[
 f\equiv g\quad\Longleftrightarrow\quad f+g\in\mathscr A^+P_k.
\]
For $f,g\in P_k(\omega)$, write
\[
 f\equiv_\omega g\quad\Longleftrightarrow\quad
 f+g\in\mathscr A^+P_k+P_k^-(\omega).
\]
\end{definition}

The associated weight quotient is
\[
 QP_k(\omega)=
 \frac{P_k(\omega)}
 {\bigl(\mathscr A^+P_k\cap P_k(\omega)\bigr)+P_k^-(\omega)}.
\]
The weight filtration is preserved by $\GL_k$, and each
$QP_k(\omega)$ is consequently a $\GL_k$-module
\cite{Walker-Wood}. Its relation with the full quotient is the
noncanonical vector-space isomorphism
\begin{equation}\label{cttong}
 (QP_k)_n\cong\bigoplus_{\deg\omega=n}QP_k(\omega).
\end{equation}
The successive quotients of this filtration need not split as
$\GL_k$-modules. The left exactness of the fixed-subspace functor,
applied successively to the filtration, gives
\[
 \dim((QP_k)_n)^{\GL_k}
 \leq\sum_{\deg\omega=n}\dim QP_k(\omega)^{\GL_k}.
\]
Thus computations in the associated quotients provide an upper
bound; a proposed invariant representative must also satisfy the
fixed-space equations in the full quotient.

For $f\in P_k$, write $[f]$ for its class in $QP_k$. For
$f\in P_k(\omega)$, write $[f]_\omega$ for its class in
$QP_k(\omega)$. If $R$ is a set of such polynomials, $[R]$ and
$[R]_\omega$ denote the corresponding sets of classes.
For a monomial \(b\) and a polynomial \(f\), write
\(\operatorname{coeff}_b(f)\in\F\) for the coefficient of \(b\)
in \(f\).

To specify polynomial representatives by their ordered positive
exponents, we use monomial quasisymmetric polynomials.

\begin{definition}\label{def:monomial-quasisymmetric}
Let \(k\geq1\), let \(1\leq t\leq k\), and let
\(\mathbf a=(a_1,\ldots,a_t)\) be a tuple of positive integers.
Put \(|\mathbf a|=a_1+\cdots+a_t\). Define
\[
 M_{\mathbf a}^{(k)}
 =\sum_{1\leq i_1<\cdots<i_t\leq k}
     x_{i_1}^{a_1}\cdots x_{i_t}^{a_t}
 \in(P_k)_{|\mathbf a|}.
\]
\end{definition}

A nonconstant monomial determines its tuple \(\mathbf a\) by deleting the
zero entries of its exponent vector. Thus different tuples give
disjoint sets of monomials, and \(M_{\mathbf a}^{(k)}\) has
exactly \(\binom kt\) terms. The coefficient sets in
Proposition~\ref{mdbt2} specify the degree-$17$ representatives
by this notation.

Let $(P_k)^0$ be the span of the monomials in which at least one
variable has exponent zero, and let $(P_k)^{>0}$ be the span of the
monomials in which every variable has positive exponent. Positive
Steenrod operations preserve the support of each nonzero resulting
monomial. Hence both spaces are $\mathscr A$-submodules, and
\[
 P_k=(P_k)^0\oplus(P_k)^{>0},\qquad
 QP_k=(QP_k)^0\oplus(QP_k)^{>0},
\]
where $(QP_k)^\varepsilon=\F\otimes_{\mathscr A}
(P_k)^\varepsilon$ for $\varepsilon\in\{0,>0\}$. Write
$(QP_k)^\varepsilon(\omega)$ for the associated quotient of the
weight filtration on $(QP_k)^\varepsilon$. Equivalently, it is
formed using $(P_k)^\varepsilon\cap P_k(\omega)$ and
$(P_k)^\varepsilon\cap P_k^-(\omega)$. For $n>0$ and
$\deg\omega=n$, decomposition by the set of variables in the
support gives \cite{Walker-Wood}
\begin{equation}\label{ctad}
 \dim(QP_k)^0(\omega)=
 \sum_{\mu(n)\leq j\leq k-1}\binom kj
       \dim(QP_j)^{>0}(\omega).
\end{equation}
The sum is empty when $\mu(n)>k-1$. The support decomposition is
a vector-space decomposition and is preserved by permutations of
the variables; general linear substitutions can change support.

\begin{definition}\label{dnqhtt}
For monomials $x,y\in P_k$ of the same degree, define $x<y$ if
either $\omega(x)<\omega(y)$, or $\omega(x)=\omega(y)$ and
$\sigma(x)<\sigma(y)$.
\end{definition}

\begin{definition}\label{dtcnd}
A monomial $x\in P_k$ is inadmissible if there exists a finite,
possibly empty, family of monomials $y_1,\ldots,y_m$ of the same
degree such that $y_j<x$ for every $j$ and
$x+\sum_{j=1}^m y_j\equiv0$. It is admissible if it is not
inadmissible.

A monomial $u$ of positive degree is strictly inadmissible if,
with $s=\max\{i:\omega_i(u)>0\}$, there are monomials
$u_j<u$ of degree $\deg u$ and polynomials $u'_r$ of degree
$\deg u-2^r$ satisfying
\[
 u=\sum_j u_j+\sum_{0\leq r<s}\Sq^{2^r}(u'_r).
\]
\end{definition}

The classes of the admissible monomials of degree $n$ form a basis
of $(QP_k)_n$. Indeed, reduction in the finite monomial order gives
spanning, while the largest monomial in a nonzero relation would
contradict admissibility. The following multiplication criteria are
due to Kameko and Sum, respectively \cite{Kameko,Sum}.

\begin{theorem}\label{dlKS}
Let $z,w\in P_k$ be monomials and let $r\geq1$. If $z$ is
strictly inadmissible, $\omega_r(z)\ne0$, and
$\omega_j(z)=0$ for $j>r$, then $zw^{2^r}$ is strictly
inadmissible.

Let $y,z\in P_k$ be monomials and let $r\geq1$. If $z$ is
inadmissible and $\omega_i(y)=0$ for $i>r$, then $yz^{2^r}$ is
inadmissible.
\end{theorem}

\begin{definition}\label{spi}
A monomial $z=x_1^{b_1}\cdots x_k^{b_k}$ is a spike if
$b_i=2^{d_i}-1$ for integers $d_i\geq0$. A spike of positive
degree is minimal if its positive parameters occupy the first
$r$ positions, with
\[
 d_1>\cdots>d_{r-1}\geq d_r>0,\qquad d_j=0\quad(j>r).
\]
For $r=1$, the condition on the positive parameters is $d_1>0$.
The monomial $1$ is the minimal spike of degree zero.
\end{definition}

If $g\in P_k$ is admissible and $r\geq1$, then
$(x_1\cdots x_k)^{2^r-1}g^{2^r}$ is admissible
\cite[Theorem~2.1]{Nam}. If $\mu(n)\leq k$, the degree-$n$
minimal spike exists and is unique with the ordering in
Definition~\ref{spi}. Singer's criterion is as follows
\cite{Singer2}.

\begin{theorem}\label{dlSin}
Let $x\in P_k$ be a monomial of degree $n$ with $\mu(n)\leq k$,
and let $z\in P_k$ be the minimal spike of degree $n$. If
$\omega(x)<\omega(z)$, then $x\in\mathscr A^+P_k$.
\end{theorem}

For $k\geq2$, let $\sigma_d:P_k\longrightarrow P_k$, with
$1\leq d<k$, interchange $x_d$ and $x_{d+1}$ and fix the
remaining variables. Let $\sigma_k$ replace $x_1$ by $x_1+x_2$
and fix $x_2,\ldots,x_k$. These substitutions commute with the
Steenrod action. The first $k-1$ generate the symmetric group
$\Sigma_k$, and all $k$ generate $\GL_k$. Therefore
\[
 [f]_\omega\in QP_k(\omega)^{\GL_k}
 \quad\Longleftrightarrow\quad
 \sigma_d(f)+f\equiv_\omega0\quad(1\leq d\leq k).
\]
The symmetric fixed subspace is determined by the same equations
for $1\leq d<k$. On the full quotient, the corresponding
conditions use $\equiv$ instead of $\equiv_\omega$. If $\omega$ is the minimal-spike
weight, Singer's criterion makes every lower-weight monomial hit,
so the natural map identifies $[f]_\omega$ with $[f]$.

{\bf The Singer transfer.} Let $e \in \Ext^{1}_{\mathscr{A}}(\Sigma^{-1} \F, \F[x])$ denote the nontrivial extension class represented by the short exact sequence of $\mathscr{A}$-modules
\[
0 \longrightarrow \F[x] \longrightarrow \widehat{\F[x]} \longrightarrow \Sigma^{-1} \F \longrightarrow 0,
\]
where $\widehat{\F[x]}$ is the submodule of elements of degree $\geq -1$ in the Laurent polynomial algebra $\F[x^{\pm 1}]$, equipped with an $\mathscr{A}$-module structure extending that on $\F[x]$.

The $k$-fold external product of $e$ has cohomological degree $k$ and is the class
\[
e^{\smile k}
\in
\Ext^{k}_{\mathscr{A}}(\Sigma^{-k}\F,P_k),
\]
where the coefficient module is identified by
\[
P_k\cong(\F[x])^{\otimes k}.
\]
For any $\mathscr A$-module $\mathscr N$, cap product with $e^{\smile k}$ gives the natural homomorphism
\[
\Tor_{k}^{\mathscr{A}}(\F,\Sigma^{-k}\mathscr N)
\longrightarrow
\Tor_{0}^{\mathscr{A}}(\F,P_k\otimes_{\F}\mathscr N)
=
\F\otimes_{\mathscr A}(P_k\otimes_{\F}\mathscr N).
\]
The Singer transfer \cite{Singer} is the dual of this cap-product homomorphism.

{\bf The lambda algebra and the $E_1$-level of the Singer transfer.} Beyond Singer's algebraic transfer, the mod $2$ lambda algebra $\Lambda$ of the six authors \cite{BCKQRS} is an important differential bigraded algebra for computing the cohomology of $\mathscr A$.  Its cohomology is the $E_2$-term of the classical Adams spectral sequence, and the lambda complex may be viewed as an $E_1$-model for that computation.  We use the convention of Singer and Chon--Ha \cite{CHL}, which is obtained from the original convention of \cite{BCKQRS} by reversing the order of every lambda monomial.  In the homological--stem grading, the generators satisfy $\lambda_n\in\Lambda^{1,n}$ for $n\geq0$, equivalently $\lambda_n$ has internal degree $n+1$.  In this convention the admissible-form relations are
\begin{equation}\label{ctlamda1}
\lambda_{2i+n+1}\lambda_i
=
\sum_{j\geq0}\binom{n-j-1}{j}
\lambda_{2i+j+1}\lambda_{i+n-j},
\qquad i,n\geq0,
\end{equation}
and the differential is
\begin{equation}\label{ctlamda2}
\delta(\lambda_{n-1})
=
\sum_{j\geq1}\binom{n-j-1}{j}
\lambda_{j-1}\lambda_{n-j-1},
\qquad n\geq1.
\end{equation}
All binomial coefficients are reduced modulo two and are understood to be zero unless the lower entry lies between zero and the upper entry.  Thus the displayed sums are finite; in particular, relation \eqref{ctlamda1} with $n=0$ reads $\lambda_{2i+1}\lambda_i=0$.

For nonnegative integers $j_1,\ldots,j_k$, the element $\lambda_{j_1}\cdots\lambda_{j_k}$ is a monomial of length $k$.  Put
\[
\Lambda^{k,n}
=
{\rm span}\big\{\lambda_{j_1}\cdots\lambda_{j_k}:j_m\geq0,\ \sum_{m=1}^k j_m=n\big\}.
\]
The relations \eqref{ctlamda1} give an additive basis of $\Lambda^{k,n}$ consisting of the admissible monomials, namely those satisfying
\[
j_i\leq2j_{i+1}
\qquad(1\leq i<k).
\]
The differential has bidegree $(1,-1)$,
\[
\delta:\Lambda^{k,n}\longrightarrow\Lambda^{k+1,n-1},
\]
so it preserves the internal degree $k+n$.  With this grading convention,
\[
\frac{\ker(\delta:\Lambda^{k,n}\to\Lambda^{k+1,n-1})}
{\im(\delta:\Lambda^{k-1,n+1}\to\Lambda^{k,n})}
\cong
\Ext_{\mathscr A}^{k,k+n}(\F,\F).
\]
Let \(S_\Lambda:\Lambda\longrightarrow\Lambda\) be the
differential-algebra endomorphism determined by
\[
S_\Lambda(\lambda_{j_1}\cdots\lambda_{j_k})
=
\lambda_{2j_1+1}\cdots\lambda_{2j_k+1}.
\]
It respects the relations and commutes with \(\delta\), and therefore
induces the classical algebraic squaring operation \(\Sq^0\) on
the Ext groups. In the homological--stem grading,
\[
 S_\Lambda:\Lambda^{k,n}\longrightarrow\Lambda^{k,2n+k}.
\]

The graded Hopf dual of $H^*((\F)^{\oplus k};\F)=P_k$ is the divided-power algebra \cite{Walker-Wood}
\[H_*((\F)^{\oplus k};\F)
=\Gamma_k:=P_k^\vee=\Gamma(a_1^{(1)},\ldots,a_k^{(1)}).\] Here $a_{i}^{(1)} = a_i$ serves as the linear dual to $x_{i}\in H^{1}((\F)^{\oplus k}; \F).$  Denote by $\langle-,-\rangle$ the dual pairing between $H_*((\F)^{\oplus k}; \F)$ and $H^{*}((\F)^{\oplus k}; \F).$ Consequently $\langle a_i,x_j\rangle = 1$ if $i = j$ and $0$ otherwise. The dual Steenrod operation $$\Sq^{\ell}_*: \Hom((P_k)_{n}, \F)\longrightarrow \Hom((P_k)_{n-\ell}, \F)$$ of $\Sq^{\ell}: (P_k)_{n-\ell}\longrightarrow (P_k)_{n}$ is defined by $\Sq^{\ell}_*(u) = v$ for $u\in \Hom((P_k)_{n}, \F),$ where $$ v(f) = (\Sq^{\ell}_*(u))(f) = u(\Sq^{\ell}(f)),\ \forall f\in (P_k)_{n-\ell}.$$
Let \(S_\Gamma:\Gamma_k\longrightarrow\Gamma_k\) be the
\(\F\)-linear operation defined by
\[
S_\Gamma\big(a_1^{(i_1)}\cdots a_k^{(i_k)}\big)
=
a_1^{(2i_1+1)}\cdots a_k^{(2i_k+1)}.
\]
The rank is determined by the divided-power algebra on which the
operation acts. Following \cite{Hung0}, its interaction with the
dual Steenrod squares is
\[
\Sq_*^{2\ell+1}S_\Gamma=0,
\qquad
\Sq_*^{2\ell}S_\Gamma=S_\Gamma\Sq_*^\ell
\]
for every \(\ell\geq0\). These identities show that
\(S_\Gamma((\mathscr D_k)_n)\subseteq(\mathscr D_k)_{2n+k}\).
Since its restriction to primitives is degreewise dual to the
\(\GL_k\)-equivariant Kameko homomorphism, it induces
\[
 \overline S_\Gamma:\T_{k,n}\longrightarrow\T_{k,2n+k}
 \qquad(n\geq0).
\]
Given that $\Sq^{\ell}(x_i^s)=\binom{s}{\ell}x_i^{s+\ell}$, dualization gives the formula used in Section~\ref{s33}:
\[
\Sq_*^{\ell}(a_i^{(n)})
=
\binom{n-\ell}{\ell}a_i^{(n-\ell)},
\qquad i=1,2,\ldots,k.
\]
In particular,
\[
\Sq_*^{\ell}(a_i^{(2\ell)})=a_i^{(\ell)}.
\]
The dual Cartan formula is
\[
\Sq_*^\ell(yz)=\sum_{r=0}^\ell \Sq_*^r(y)\Sq_*^{\ell-r}(z).
\]
If $y\in\mathscr D_k$, then $\Sq_*^r(y)=0$ for every $r>0$, and the formula reduces to
\[
\Sq_*^\ell(yz)=y\Sq_*^\ell(z).
\]

The $\F$-linear map of Chon and Ha \cite{CHL} is defined on the whole divided-power algebra
\[
\psi_k:P_k^\vee\longrightarrow\Lambda^k
:=\bigoplus_{n\geq0}\Lambda^{k,n}.
\]
Its initial value is
\[
\psi_1(a_1^{(j)})=\lambda_j,
\]
and its recursive formula is
\[
\psi_k(a_1^{(j_1)}\cdots a_k^{(j_k)})
=
\sum_{h\geq j_1}\lambda_h\,
\psi_{k-1}\left(
\Sq_*^{h-j_1}(a_2^{(j_2)}\cdots a_k^{(j_k)})
\right).
\]
For a monomial of total divided-power degree $n$, the sum is finite and the image belongs to $\Lambda^{k,n}$.  This chain-level homomorphism is the $E_1$-level representative of the Singer transfer.  More precisely, if $\zeta\in\mathscr D_k$ is homogeneous of degree $n$ and represents a coinvariant class
\[
[\zeta]\in\T_{k,n},
\]
then $\psi_k(\zeta)$ is a cycle in $\Lambda^{k,n}$, its homology class depends only on $[\zeta]$, and
\[
[\psi_k(\zeta)]=\Tr_k([\zeta])
\in
\Ext_{\mathscr A}^{k,k+n}(\F,\F).
\]

\begin{remark}\label{rem:kameko-lambda-compatibility}
The operations \(S_\Gamma\) and \(S_\Lambda\) defined above have
degree components
\[
 S_\Gamma:(\Gamma_k)_m\longrightarrow(\Gamma_k)_{2m+k},
 \qquad
 S_\Lambda:\Lambda^{k,m}\longrightarrow\Lambda^{k,2m+k}.
\]

The commutativity of Kameko's operation with the classical algebraic
\(\Sq^0\) through the Singer transfer is classical; see Minami
\cite{Minami} and Chon's exposition
\cite[Eq.~(1.20), pp.~28--29]{ChonThesis}.
The representative used here is denoted by \(\varphi_k\) in
\cite[Theorem~3.1]{CHL} and by \(\psi_k\) in
\cite[Theorem~2.4.2, pp.~46--47]{ChonThesis}.
At the level of the chosen lambda representatives, the transfer-level
commutativity admits the following refinement:
\begin{equation}\label{eq:kameko-lambda-compatibility}
\psi_k\circ S_\Gamma
=
S_\Lambda\circ\psi_k
\qquad\text{on }\Gamma_k.
\end{equation}

Indeed, the assertion is immediate for \(k=1\), since
\[
\psi_1\bigl(S_\Gamma(a_1^{(j)})\bigr)
=
\psi_1\bigl(a_1^{(2j+1)}\bigr)
=
\lambda_{2j+1}
=
S_\Lambda\bigl(\psi_1(a_1^{(j)})\bigr).
\]
Assume that the identity holds in rank \(k-1\), and write
\[
z=a_1^{(j_1)}z',
\qquad
z'=a_2^{(j_2)}\cdots a_k^{(j_k)}.
\]
Using the recursive formula for \(\psi_k\), one obtains
\[
\begin{aligned}
\psi_k(S_\Gamma z)
&=
\sum_{H\geq 2j_1+1}
\lambda_H\,
\psi_{k-1}\left(
\Sq_*^{H-(2j_1+1)}S_\Gamma z'
\right)\\
&=
\sum_{h\geq j_1}
\lambda_{2h+1}\,
\psi_{k-1}\left(
S_\Gamma\Sq_*^{h-j_1}z'
\right)\\
&=
\sum_{h\geq j_1}
S_\Lambda(\lambda_h)\,
S_\Lambda\psi_{k-1}\left(
\Sq_*^{h-j_1}z'
\right)\\
&=
S_\Lambda\left(
\sum_{h\geq j_1}
\lambda_h\,
\psi_{k-1}\left(
\Sq_*^{h-j_1}z'
\right)
\right)\\
&=
S_\Lambda\psi_k(z).
\end{aligned}
\]
Here the second equality follows from
\[
\Sq_*^{2r+1}S_\Gamma=0,
\qquad
\Sq_*^{2r}S_\Gamma=S_\Gamma\Sq_*^r,
\]
and the third equality follows from the induction hypothesis.  This
proves \eqref{eq:kameko-lambda-compatibility} on divided-power
monomials and hence on all of \(\Gamma_k\) by
\(\F\)-linearity.

Equation~\eqref{eq:kameko-lambda-compatibility} is a special
compatibility with algebraic squaring and should not be interpreted as
\(\mathscr A\)-linearity of \(\psi_k\).  In fact, \(\psi_k\) is not
\(\mathscr A\)-linear in general
\cite[Example~2.4.6, p.~48]{ChonThesis}.

For the standard divided-power pairing, one has
\[
\left\langle S_\Gamma z,f\right\rangle
=
\left\langle z,\varphi_k(f)\right\rangle
\]
whenever \(z\in(\Gamma_k)_m\) and \(f\in(P_k)_{2m+k}\).
Consequently,
\[
S_\Gamma:
(\mathscr D_k)_m\longrightarrow(\mathscr D_k)_{2m+k}
\]
is the finite-dimensional dual of
\[
\kappa_{k,2m+k}:
(QP_k)_{2m+k}\longrightarrow(QP_k)_m.
\]
Putting
\[
Z^{k,m}(\Lambda)
=
\ker\bigl(
\delta:\Lambda^{k,m}\longrightarrow\Lambda^{k+1,m-1}
\bigr),
\]
the restriction of
\eqref{eq:kameko-lambda-compatibility} to Steenrod primitives gives
the commutative diagram
\[
\begin{array}{ccc}
(\mathscr D_k)_m
& \xrightarrow{\ S_\Gamma\ } &
(\mathscr D_k)_{2m+k}\\[2mm]
{\scriptstyle\psi_k}\!\downarrow
& &
\downarrow\!{\scriptstyle\psi_k}\\[2mm]
Z^{k,m}(\Lambda)
& \xrightarrow{\ S_\Lambda\ } &
Z^{k,2m+k}(\Lambda).
\end{array}
\]
If \(\mu(2m+k)=k\), then Theorem~\ref{dlWK} and
finite-dimensional duality imply that
\[
S_\Gamma:
(\mathscr D_k)_m
\xrightarrow{\ \cong\ }
(\mathscr D_k)_{2m+k}
\]
is an isomorphism.

\end{remark}

\section{Proofs of the main transfer results}\label{s33}

This section establishes the rank-four statements by identifying their
complete proofs in the two companion preprints
\cite{Phuc2026,Phuc3-1}. It then proves Theorems~\ref{dlc2}
and~\ref{dlc3} in homology degrees $17$ and $40$. The degree-$17$ argument determines the one-dimensional invariant subspace and its polynomial representative. The degree-$40$ argument uses that representative to specify an explicit invariant lift, and computes the full invariant space, its dual primitive coinvariants, and their lambda-algebra images. The polynomial expansions and computational certificates are given here and in Section~\ref{s4}.

\subsection{Proof of Theorem~\ref{dlc1}}

The invariant calculations and the parameter reductions required for
Theorem~\ref{dlc1} are lengthy. They are presented in full in
\cite{Phuc2026}, which serves as a companion preprint to the present
manuscript for this proof. We refer the reader to Sections~3--5 and
Appendix~A of that preprint \cite{Phuc2026} for the explicit calculations by hand,
and give the precise identification of its results with the statement
above.

\begin{proof}
We first identify the notation in \cite{Phuc2026} with that used
here. The field \(\mathbb F_2\) and the Steenrod algebra
\(\mathcal A\) in that preprint are our \(\F\) and \(\A\).
Its group \(G=G_4=\operatorname{GL}_4(\mathbb F_2)\) is our
\(\GL_4\), and its degree-\(n\) cohit space is
\(Q_n=(QP_4)_n\). Its divided-power algebra
\(\operatorname{DP}(\F^4)\) is our \(P_4^\vee\), and its
primitive subspace satisfies
\[
 \mathscr P_{4,n}
 =\{z\in\operatorname{DP}_n(\F^4):
             z\Sq^a=0\text{ for every }a>0\}
 =(\mathscr D_4)_n,
\]
because its right Steenrod action is
\(z\Sq^a=\Sq_*^a(z)\). The left-dual and right-contragredient
group-action conventions give the same coinvariant quotient.
Thus finite-dimensional duality gives the canonical identification
\[
 (\mathscr P_{4,n})_G
 \cong
 \Hom_{\F}\bigl(((QP_4)_n)^{\GL_4},\F\bigr)
 =\T_{4,n}.
\]
Under this identification, the map in
\cite[equation~(1.2)]{Phuc2026} is precisely the degree-\(n\)
component of our fourth transfer.

The degrees \(A_r\) and \(B_r\) in \cite{Phuc2026} are
\[
 A_r=n_r^{(5)}=5\cdot2^r-2,\qquad
 B_r=n_r^{(17)}=17\cdot2^r-2.
\]
For every \(r\geq1\), \cite[Theorem~1.2]{Phuc2026} proves that
the fourth transfer is an isomorphism in both homology degrees.
Their internal degrees are
\[
 A_r+4=2+5\cdot2^r,\qquad
 B_r+4=2+17\cdot2^r,
\]
which gives the first two assertions of Theorem~\ref{dlc1}.

For the odd family, the parameters are unchanged:
\[
 N_{r,s,u}=n_{r,s,u}
          =2^{r+s+u}+2^{r+s}+2^s-3.
\]
By \cite[Theorem~1.3]{Phuc2026}, the fourth transfer is an
isomorphism in this homology degree for every positive triple
\((r,s,u)\), with target in internal degree \(n_{r,s,u}+4\).
This proves the remaining assertion.

For an additional proof combining computer-assisted calculations
with theoretical arguments, we refer the reader to
\cite{Phuc2026-1}.
\end{proof}

\subsection{Proof of Theorem~\ref{thm:additional-rank4}}

The complete calculations by hand for these two families are given in
\cite{Phuc3-1}. In particular, in \cite{Phuc3-1}, the transfer conclusions are established in 
Subsections~2.1--2.2, using the detailed invariant calculations in
Subsections~4.1--4.2. We identify its notation with ours and apply
its Theorems~1.3--1.4.

\begin{proof}
The symbols \(k\), \(A\), and \(G(4)\) in \cite{Phuc3-1}
denote, respectively, \(\F\), \(\A\), and \(\GL_4\) in the
present paper. Thus \(k\) in that preprint denotes the coefficient
field, and its rank variable \(q\) is specialized to \(4\).
Its polynomial algebra \(P_4\) is our \(P_4\), and
\((P_4)^*_n=(P_4^\vee)_n\) is the linear dual of \((P_4)_n\).
Its indecomposable quotient and primitive subspace are identified by
\[
 \pmb Q_n^4=(QP_4)_n,
 \qquad
 \mathscr P_A((P_4)^*_n)=(\mathscr D_4)_n,
\]
where its right Steenrod action \(\theta\Sq^i\) is our
\(\Sq_*^i(\theta)\). Consequently, finite-dimensional duality
identifies its transfer domain with ours:
\[
 k\otimes_{G(4)}\mathscr P_A((P_4)^*_n)
 \cong
 \F\otimes_{\F[\GL_4]}(\mathscr D_4)_n
 \cong \T_{4,n}.
\]
Under these identifications, its transfer \(\Tr_4^A\) is the
degree-\(n\) component of our \(\Tr_4\), and its target
\(\Ext_A^{4,4+n}(k,k)\) is our \(\Ext_{\A}^{4,4+n}\).

Cases~(ii) and~(iii) of equation~(1) in \cite{Phuc3-1}
are, respectively, \(n_{\mathrm{II}}(s,t)\) and
\(n_{\mathrm{III}}(s,t)\), with the same positive integers
\(s,t\). Thus \cite[Theorem~1.3]{Phuc3-1} proves the
isomorphism assertion for the first family when \(t\ne3\).
For the second family, \cite[Theorem~1.4]{Phuc3-1}
proves injectivity for \(t\notin\{2,3,4\}\) and the
isomorphism assertion whenever \((s,t)\ne(1,7)\).
The cases \(s\geq2\), \(t=7\) are included explicitly in
the completion of the proof of
\cite[Theorem~2.2.3, pp.~118--119]{Phuc3-1}.

At the exceptional pair,
\[
 n_{\mathrm{III}}(1,7)=2^8+2-2=256.
\]
Theorem~2.2.3 and the transfer calculation preceding
Corollary~2.2.4 in \cite[pp.~12--13]{Phuc3-1} give
\[
 \dim_{\F}\T_{4,256}=1,
 \qquad
 \im\Tr_4=\F\{h_1^2h_7^2\},
 \qquad
 \Ext_{\A}^{4,260}=\F\{h_1^2h_7^2,D_3(2)\}.
\]
The cohomology classes have the same names and bidegrees as in
\cite{Lin0}. Hence
\[
 \coker\Tr_4
 =\frac{\F\{h_1^2h_7^2,D_3(2)\}}
        {\F\{h_1^2h_7^2\}}
 =\F\{\overline{D_3(2)}\},
\]
which proves the remaining assertions.

For an additional proof combining computer-assisted calculations
with theoretical arguments, we refer the reader to
\cite[Theorem~1.1, Tables~1--2, and Section~6]{Phuc3}.
In that preprint \cite{Phuc3},
\[
 P(4)=P_4,\qquad
 Q_n(4)=(QP_4)_n,\qquad
 K_n(4)=Q_n(4)^*=(\mathscr D_4)_n,
\]
where the asterisk denotes the linear dual, and
\((K_n(4))_{\GL_4}\cong\T_{4,n}\).
Its degree families \(n_{\mathrm{II}}(s,t)\) and
\(n_{\mathrm{III}}(s,t)\) in equation~(2) use the same
parameters as here, and its map \(\Tr_{4,n}\) in equation~(1)
is our transfer in degree \(n\), with target in internal degree
\(n+4\). In particular, \(K_n(4)\) there denotes the primitive
subspace annihilated by the positive Steenrod squares,
whereas \(\K_{4,n}\) here denotes the kernel of Kameko's map.
\end{proof}

\subsection{Proof of Theorem~\ref{dlc2}}

As explained in the Introduction, the transfer in bidegree $(6,23)$
is surjective onto a one-dimensional target. It remains to prove that
its domain has dimension one. We first determine the weight
quotients of $(QP_6)_{17}$ and then compute the invariants using the
weight filtration and explicit lifts.

\begin{proposition}\label{mdbt}
Let
\[
\begin{aligned}
 \omega^{*}_{(1)}&=(3,1,1,1),&
 \omega^{*}_{(2)}&=(3,1,3),&
 \omega^{*}_{(3)}&=(3,3,2),\\
 \omega^{*}_{(4)}&=(3,5,1),&
 \omega^{*}_{(5)}&=(5,2,2),&
 \omega^{*}_{(6)}&=(5,4,1).
\end{aligned}
\]
There is an isomorphism of $\F$-vector spaces
\[
 (QP_6)_{17}\cong\bigoplus_{j=1}^{6}QP_6(\omega^{*}_{(j)}).
\]
The dimensions of these weight quotients are

\begin{center}
\begingroup
\setlength{\tabcolsep}{8pt}
\begin{tabular}{c|rrrrrr}
\(j\)&1&2&3&4&5&6\\
\hline
\(\dim QP_6(\omega^{*}_{(j)})\)&546&84&1491&70&560&384\\
\end{tabular}
\endgroup
\end{center}

\end{proposition}

\begin{proof}
The direct sum in the statement is obtained by splitting the weight
filtration as a filtration of vector spaces. The $\GL_6$-action will
be treated on the filtration itself in Proposition~\ref{mdbt2}.

We specify the finite linear algebra used below. For a degree $n$,
order the monomials of $(P_6)_n$ by their weight vectors and then by
their exponent vectors, as in Definition~\ref{dnqhtt}. A column of
the hit matrix indexed by $(r,b)$ is the coefficient vector of
$\Sq^r(x_1^{b_1}\cdots x_6^{b_6})$, where $r$ is a positive power of
two and $b_1+\cdots+b_6=n-r$. Its entry in the row indexed by the
exponent vector $a$ is
\begin{equation}\label{eq:rank6-17-cartan-matrix}
 H_n(a;(r,b))=\prod_{i=1}^{6}\binom{b_i}{a_i-b_i}\pmod2.
\end{equation}
A binomial coefficient is zero if its lower argument is negative
or exceeds its upper argument. The generation of $\mathscr A$ by
the squares $\Sq^{2^j}$, recalled in Section~\ref{s22}, implies that
these columns span $(\mathscr A^+P_6)_n$. An image with $r>n-r$
vanishes by instability, so only finitely many columns are needed.
Eliminating the greatest monomial in each relation expresses every
pivot monomial in terms of smaller monomials. The nonpivot
monomials therefore give the admissible basis, with its induced
weight filtration.

In degrees $6$ and $7$, the ambient dimensions are respectively
$\binom{11}{5}=462$ and $\binom{12}{5}=792$. The cumulative ranks
after the $\Sq^1$, $\Sq^2$, and $\Sq^4$ columns are respectively
$(167,272,272)$ and $(295,491,491)$. The corresponding quotient
dimensions are $190$ and $301$, in agreement with \cite{MKR}.
Sorting the nonpivot monomials by weight gives
\[
 \dim QP_6(2,2)=105,\qquad
 \dim QP_6(4,1)=84,\qquad
 \dim QP_6(6)=1
\]
in degree $6$, and
\[
\begin{aligned}
 \dim QP_6(1,1,1)&=41,\qquad
 \dim QP_6(1,3)=15,\\
 \dim QP_6(3,2)&=210,\qquad
 \dim QP_6(5,1)=35
\end{aligned}
\]
in degree $7$. These are all the nonzero weight quotients in those
degrees. In degree $6$, the only positive monomial is
$x_1x_2x_3x_4x_5x_6$, and Kameko's homomorphism sends its class
to $1$. It follows that
\[
 \K_{6,6}
 =((QP_6)_6)^0
 \cong (QP_6)^0(2,2)\oplus(QP_6)^0(4,1).
\]
Thus the kernel has dimension $105+84=189$. In degree $7$ the
weight filtration similarly gives the vector-space isomorphism
\[
 (QP_6)_7\cong QP_6(1,1,1)\oplus QP_6(1,3)
              \oplus QP_6(3,2)\oplus QP_6(5,1).
\]

Now let $T$ be an admissible degree-$17$ monomial. The minimal spike
$z=x_1^{15}x_2x_3$ has weight $(3,1,1,1)$. Since the parity of the
degree equals the parity of the number of odd exponents,
$\omega_1(T)$ is odd. Theorem~\ref{dlSin} excludes
$\omega_1(T)=1$, and there are only six variables. Consequently
$\omega_1(T)$ is $3$ or $5$.

If $\omega_1(T)=3$, write
$T=x_ix_jx_\ell u^2$, where $i<j<\ell$ and $u$ has degree $7$.
The contrapositive of Theorem~\ref{dlKS} shows that $u$ is
admissible: otherwise its product with the squarefree factor
$x_ix_jx_\ell$ after squaring would be inadmissible. The degree-$7$
weight calculation therefore gives
\[
 \omega(u)\in\{(1,1,1),(1,3),(3,2),(5,1)\},
 \qquad
 \omega(T)\in\{\omega^*_{(1)},\omega^*_{(2)},
                \omega^*_{(3)},\omega^*_{(4)}\}.
\]
If $\omega_1(T)=5$, write
$T=(\prod_{i\ne j}x_i)v^2$ for the unique missing index $j$,
where $v$ has degree $6$. The same argument shows that $v$ is
admissible. Its possible weights are $(2,2)$, $(4,1)$, and $(6)$.
The first two give $\omega^*_{(5)}$ and $\omega^*_{(6)}$.
In the third case $v=x_1\cdots x_6$, so
$T=x_j^2\prod_{i\ne j}x_i^3$ has weight $(5,6)$. The Cartan
formula gives
\[
 \Sq^1\!\left(x_j\prod_{i\ne j}x_i^3\right)
 =x_j^2\prod_{i\ne j}x_i^3
  +\sum_{i\ne j}x_jx_i^4\prod_{\ell\ne i,j}x_\ell^3.
\]
Every monomial in the sum has weight $(5,4,1)$, which is strictly
smaller than $(5,6)$. Hence $T$ is congruent modulo hits to a sum
of smaller monomials and is inadmissible. This excludes the
squarefree case and proves that only the six weights in the
statement can occur. Splitting the resulting finite filtration
as vector spaces proves the asserted isomorphism.

For completeness, the degree-$17$ matrix
\eqref{eq:rank6-17-cartan-matrix} has $\binom{22}{5}=26334$ rows.
The cumulative ranks after its $\Sq^1$, $\Sq^2$, $\Sq^4$, and $\Sq^8$
columns are
\[
 11516,\qquad20195,\qquad23199,\qquad23199.
\]
The $\Sq^{16}$ columns vanish by instability. There are therefore
$26334-23199=3135$ nonpivot monomials. Their counts in the six
weights, in the displayed order, are
$546,84,1491,70,560,384$, which proves the dimension table. The
matrix entries and the prescribed monomial order specify each
reduction; the computational method is also recorded in
Section~\ref{s4}. We give the positive-support calculation for
the first weight explicitly, including its spanning argument and
linear independence.

The decomposition by support gives
\[
 QP_6(\omega^*_{(1)})
 \cong (QP_6)^0(\omega^*_{(1)})
           \oplus(QP_6)^{>0}(\omega^*_{(1)}).
\]
By the rank-three, rank-four, and rank-five calculations in
\cite{Kameko,Sum,Ph},
\[
 \dim (QP_h)^{>0}(\omega^*_{(1)})=
 \begin{cases}
 7,&h=3,\\
 18,&h=4,\\
 21,&h=5.
 \end{cases}
\]
Consequently \eqref{ctad} gives
\[
 \dim (QP_6)^0(\omega^*_{(1)})
 =\binom63\,7+\binom64\,18+\binom65\,21
 =140+270+126=536.
\]

Let $T=x_1^{a_1}\cdots x_6^{a_6}$ be a monomial in
$(P_6)^{>0}$ of weight $\omega^*_{(1)}=(3,1,1,1)$.
The sum of the entries of this weight vector is six, so the total
number of nonzero binary digits among $a_1,\ldots,a_6$ is six.
Each exponent is positive and therefore has at least one nonzero
binary digit. Consequently, every exponent has exactly one such
digit, and the multiset of exponents is
$\{1,1,1,2,4,8\}$. We show directly that the ten monomials displayed
below span $(QP_6)^{>0}(\omega^*_{(1)})$.

Let $a,b,c,d,e,f$ be distinct elements of $\{1,\ldots,6\}$, and put
$U=x_ax_bx_c$. The Cartan formula gives
\begin{align*}
\Sq^2\bigl(Ux_d^2x_e^2x_f^8\bigr)
&=U\bigl(x_d^4x_e^2+x_d^2x_e^4\bigr)x_f^8\\
&\quad+\bigl(x_a^2x_b^2x_c+x_a^2x_bx_c^2
                  +x_ax_b^2x_c^2\bigr)x_d^2x_e^2x_f^8.
\end{align*}
Indeed, a nonzero contribution of total square degree two either
applies $\Sq^2$ to one of $x_d^2,x_e^2$, or applies $\Sq^1$ to two
of the three factors $x_a,x_b,x_c$. The last three monomials in
the displayed identity have exactly one odd exponent. Their first
weight coordinate is therefore one, whereas the first weight
coordinate of the minimal spike of degree $17$ is three. Each of
these three monomials is hit by Theorem~\ref{dlSin}. Since the
left-hand side is also hit, it follows that
\[
 Ux_d^4x_e^2x_f^8\equiv Ux_d^2x_e^4x_f^8.
\]
Thus we may interchange the exponents $2$ and $4$ modulo hit
polynomials.

The same argument for the exponents $4$ and $8$ uses the identity
\begin{align*}
\Sq^4\bigl(Ux_d^2x_e^4x_f^4\bigr)
&=Ux_d^2\bigl(x_e^8x_f^4+x_e^4x_f^8\bigr)\\
&\quad+\bigl(x_a^2x_b^2x_c+x_a^2x_bx_c^2
                  +x_ax_b^2x_c^2\bigr)x_d^4x_e^4x_f^4.
\end{align*}
Here a nonzero contribution of total square degree four either
applies $\Sq^4$ to one of $x_e^4,x_f^4$, or applies $\Sq^2$ to
$x_d^2$ and $\Sq^1$ to two of $x_a,x_b,x_c$. Again, every monomial
on the second line has first weight coordinate one and is hit.
Consequently,
\[
 Ux_d^2x_e^8x_f^4\equiv Ux_d^2x_e^4x_f^8.
\]
The interchanges of $2$ with $4$ and of $4$ with $8$ generate all
permutations of these three exponents. We may therefore arrange
$2,4,8$ in increasing order of their variable indices without
changing the cohit class.

After making this arrangement, either the exponent of $x_1$ is
one or it is two. In the latter case, write the monomial as
$x_1^2x_ax_bx_cx_e^4x_f^8$, where
$\{a,b,c,e,f\}=\{2,\ldots,6\}$. A further application of the
Cartan formula yields
\begin{align*}
\Sq^1\bigl(x_1x_ax_bx_cx_e^4x_f^8\bigr)
&=x_1^2x_ax_bx_cx_e^4x_f^8\\
&\quad+x_1\bigl(x_a^2x_bx_c+x_ax_b^2x_c
                       +x_ax_bx_c^2\bigr)x_e^4x_f^8.
\end{align*}
Hence its class is the sum of three classes represented by
monomials whose $x_1$-exponent is one. Applying the preceding
interchanges to each of these three monomials arranges its
exponents $2,4,8$ in increasing variable order while leaving the
$x_1$-exponent equal to one. Thus every positive monomial of weight
$\omega^*_{(1)}$ is congruent modulo hits to a sum of monomials
having exponent one on $x_1$ and on two further variables, with
the exponents $2,4,8$ assigned in increasing order to the remaining
three variables. There are exactly $\binom{5}{2}=10$ such
monomials, namely:

\begin{center}
\begin{tabular}{lrr}
${\rm adm}_{537}=x_1x_2x_3x_4^{2}x_5^{4}x_6^{8}$, & \multicolumn{1}{l}{${\rm adm}_{538}=x_1x_2x_3^{2}x_4x_5^{4}x_6^{8}$,} & \multicolumn{1}{l}{${\rm adm}_{539}=x_1x_2x_3^{2}x_4^{4}x_5x_6^{8}$,} \\
${\rm adm}_{540}=x_1x_2x_3^{2}x_4^{4}x_5^{8}x_6$, & \multicolumn{1}{l}{${\rm adm}_{541}=x_1x_2^{2}x_3x_4x_5^{4}x_6^{8}$,} & \multicolumn{1}{l}{${\rm adm}_{542}=x_1x_2^{2}x_3x_4^{4}x_5x_6^{8}$,} \\
${\rm adm}_{543}=x_1x_2^{2}x_3x_4^{4}x_5^{8}x_6$, & \multicolumn{1}{l}{${\rm adm}_{544}=x_1x_2^{2}x_3^{4}x_4x_5x_6^{8}$,} & \multicolumn{1}{l}{${\rm adm}_{545}=x_1x_2^{2}x_3^{4}x_4x_5^{8}x_6$,} \\
${\rm adm}_{546}=x_1x_2^{2}x_3^{4}x_4^{8}x_5x_6.$ &       &  
\end{tabular}
\end{center}

The preceding spanning argument shows that
$\mathcal R=\{[\operatorname{adm}_i]:537\leq i\leq546\}$ spans
$(QP_6)^{>0}(\omega^*_{(1)})$. To prove independence, suppose that
\begin{equation}\label{pttt}
 S=\sum_{537\leq i\leq546}\gamma_i\operatorname{adm}_i\equiv0,
 \qquad \gamma_i\in\F.
\end{equation}
Here ordinary cohit congruence suffices: every degree-$17$ monomial
of weight strictly smaller than $\omega^*_{(1)}$ is hit by
Theorem~\ref{dlSin}.

We use the substitution maps considered in \cite{Phuc-Sum} with
the following explicit index convention. Let $1\leq i\leq6$ and
let $L=(\ell_1,\ldots,\ell_r)$ satisfy
$i<\ell_1<\cdots<\ell_r\leq6$; the empty sequence is allowed
when $r=0$. Define $p_{(i,L)}:P_6\longrightarrow P_5$ by
\[
 p_{(i,L)}(x_h)=
 \begin{cases}
 x_h,&h<i,\\
 \displaystyle\sum_{d=1}^{r}x_{\ell_d-1},&h=i,\\
 x_{h-1},&h>i.
 \end{cases}
\]
For a singleton $L=(j)$, write $p_{(i,j)}=p_{(i,L)}$.
The assignments above determine a homomorphism of graded
$\F$-algebras $p_{(i,L)}$.
For each $1\leq h\leq6$, put
\[
 y_h=p_{(i,L)}(x_h)\in(P_5)_1
 =\operatorname{span}_{\F}\{x_1,\ldots,x_5\}.
\]
The unstable Steenrod action on these linear forms gives
\[
 \Sq^s(y_h)=
 \begin{cases}
 y_h,&s=0,\\
 y_h^2,&s=1,\\
 0,&s>1.
 \end{cases}
\]
These identities also hold when $y_h=0$, in particular when
$L$ is empty and $h=i$. Since $p_{(i,L)}$ is an algebra
homomorphism, they imply
\[
 \Sq^s\bigl(p_{(i,L)}(x_h)\bigr)
 =p_{(i,L)}\bigl(\Sq^s(x_h)\bigr)
 \qquad(1\leq h\leq6,\ s\geq0).
\]
The same compatibility holds on constants. Repeated application
of the Cartan formula extends it to every monomial, and
$\F$-linearity then gives
\[
 \Sq^s\bigl(p_{(i,L)}(f)\bigr)
 =p_{(i,L)}\bigl(\Sq^s(f)\bigr)
 \qquad(f\in P_6,\ s\geq0).
\]
Thus $p_{(i,L)}$ commutes with the Steenrod action. It also preserves the weight filtration. Indeed,
writing each monomial as a product of its binary Frobenius factors
shows that any repeated assignment to one variable produces a
binary carry; at the first digit where a carry occurs the weight
decreases. Thus no resulting monomial has a larger lexicographic
weight. Finally, let
\[
 m=x_1^{a_1}\cdots x_6^{a_6}\in P_6,
 \qquad a_h>0 \quad\text{for every }1\leq h\leq6.
\]
Since $p_{(i,L)}$ is an algebra homomorphism, its defining
formulas give
\[
 p_{(i,L)}(m)
 =
 p_{(i,L)}(x_i)^{a_i}
 \left(\prod_{h=1}^{i-1}x_h^{a_h}\right)
 \left(\prod_{h=i+1}^{6}x_{h-1}^{a_h}\right).
\]
The product of the last two factors is divisible by
$x_1\cdots x_5$, since each of the five variables occurs
with a positive exponent. Hence every monomial occurring
with nonzero coefficient in $p_{(i,L)}(m)$ also has a
positive exponent on each of $x_1,\ldots,x_5$.
If $L$ is empty, then $p_{(i,L)}(m)=0$.
Together with Steenrod equivariance and preservation of
the weight filtration, this shows that the substitution
induces a linear map
\[
 (QP_6)^{>0}(\omega^*_{(1)})
 \longrightarrow (QP_5)^{>0}(\omega^*_{(1)}).
\]
The latter space has the following twenty-one-element basis
\cite{Ph}. Its positive-support qualification is essential: the
full weight quotient has dimension
$\binom53\,7+\binom54\,18+21=181$.

\begin{center}
\begin{tabular}{lll}
${\rm Adm}_{1}=x_1x_2x_3x_4^{2}x_5^{12}$, & ${\rm Adm}_{2}=x_1x_2x_3^{2}x_4x_5^{12}$, & ${\rm Adm}_{3}=x_1x_2x_3^{2}x_4^{12}x_5$, \\
${\rm Adm}_{4}=x_1x_2x_3^{2}x_4^{4}x_5^{9}$, & ${\rm Adm}_{5}=x_1x_2x_3^{2}x_4^{5}x_5^{8}$, & ${\rm Adm}_{6}=x_1x_2x_3^{3}x_4^{4}x_5^{8}$, \\
${\rm Adm}_{7}=x_1x_2^{3}x_3x_4^{4}x_5^{8}$, & ${\rm Adm}_{8}=x_1x_2^{2}x_3x_4x_5^{12}$, & ${\rm Adm}_{9}=x_1x_2^{2}x_3x_4^{12}x_5$, \\
${\rm Adm}_{10}=x_1x_2^{2}x_3x_4^{4}x_5^{9}$, & ${\rm Adm}_{11}=x_1x_2^{2}x_3x_4^{5}x_5^{8}$, & ${\rm Adm}_{12}=x_1x_2^{2}x_3^{12}x_4x_5$, \\
${\rm Adm}_{13}=x_1x_2^{2}x_3^{4}x_4x_5^{9}$, & ${\rm Adm}_{14}=x_1x_2^{2}x_3^{5}x_4x_5^{8}$, & ${\rm Adm}_{15}=x_1x_2^{3}x_3^{4}x_4x_5^{8}$, \\
${\rm Adm}_{16}=x_1x_2^{2}x_3^{4}x_4^{9}x_5$, & ${\rm Adm}_{17}=x_1x_2^{2}x_3^{5}x_4^{8}x_5$, & ${\rm Adm}_{18}=x_1x_2^{3}x_3^{4}x_4^{8}x_5$, \\
${\rm Adm}_{19}=x_1^{3}x_2x_3x_4^{4}x_5^{8}$, & ${\rm Adm}_{20}=x_1^{3}x_2x_3^{4}x_4x_5^{8}$, & ${\rm Adm}_{21}=x_1^{3}x_2x_3^{4}x_4^{8}x_5.$
\end{tabular}
\end{center}

Applying $p_{(1,3)}$ to \eqref{pttt} and reducing in the displayed
rank-five basis gives
\[
\begin{aligned}
 p_{(1,3)}(S)
 &= (\gamma_{538}+\gamma_{544}+\gamma_{545})\operatorname{Adm}_7
       +\gamma_{544}\operatorname{Adm}_8
       +\gamma_{545}\operatorname{Adm}_9
       +\gamma_{546}\operatorname{Adm}_{12}\\
 &\quad +(\gamma_{539}+\gamma_{544}+\gamma_{546})\operatorname{Adm}_{15}
       +(\gamma_{540}+\gamma_{545}+\gamma_{546})\operatorname{Adm}_{18}
 \equiv0.
\end{aligned}
\]
Independence of $[\operatorname{Adm}_8]$,
$[\operatorname{Adm}_9]$, and $[\operatorname{Adm}_{12}]$ first
gives $\gamma_{544}=\gamma_{545}=\gamma_{546}=0$. The coefficients
of $\operatorname{Adm}_7$, $\operatorname{Adm}_{15}$, and
$\operatorname{Adm}_{18}$ then give
$\gamma_{538}=\gamma_{539}=\gamma_{540}=0$. Thus \eqref{pttt}
reduces to
\begin{equation}\label{pttt2}
 S=\gamma_{537}\operatorname{adm}_{537}
       +\sum_{541\leq i\leq543}\gamma_i\operatorname{adm}_i
 \equiv0.
\end{equation}
Applying $p_{(1,2)}$ to this relation yields
\[
 p_{(1,2)}(S)
 =\gamma_{541}\operatorname{Adm}_{19}
   +\gamma_{542}\operatorname{Adm}_{20}
   +\gamma_{543}\operatorname{Adm}_{21}\equiv0.
\]
The three displayed basis classes are independent, so
$\gamma_{541}=\gamma_{542}=\gamma_{543}=0$.
At this stage $S=\gamma_{537}\operatorname{adm}_{537}\equiv0$.
We now apply $p_{(1,4)}$ and obtain
\[
 p_{(1,4)}(S)=\gamma_{537}\operatorname{Adm}_{6}\equiv0.
\]
Since $[\operatorname{Adm}_{6}]\ne0$, the last coefficient
$\gamma_{537}$ is zero. This proves that $\mathcal R$ is a basis
of the positive part, which has dimension ten. Adding its
dimension to the zero-support dimension $536$ gives the full
minimal-weight dimension $546$.
\end{proof}

We next compute the invariant subspaces of the weight quotients and
then determine which graded invariant lifts to the full quotient.
This keeps the lower-weight terms in the calculation.

\begin{proposition}\label{mdbt2}
The vector space $((QP_6)_{17})^{\GL_6}$ is one-dimensional.
\end{proposition}

\begin{proof}
Put $M=(QP_6)_{17}$ and let $F_j$ be the image in $M$ of
$P_6(\omega^*_{(j)})$, with $F_0=0$. Linear substitutions preserve
the weight filtration, and the Steenrod hit subspace is stable
under $\GL_6$. Thus the $F_j$ are $\GL_6$-submodules,
$F_6=M$, and
\[
 F_j/F_{j-1}\cong Q_j:=QP_6(\omega^*_{(j)}).
\]
For each $Q_j$, reduce the coefficients of
$(\sigma_d-1)b$ in its ordered nonpivot basis, where $b$ ranges
over that basis. The common kernel of the resulting matrices
for $1\leq d\leq5$ is $Q_j^{\Sigma_6}$; adjoining the matrix
for $\sigma_6$ gives $Q_j^{\GL_6}$. Reduction uses
\eqref{eq:rank6-17-cartan-matrix}, followed by passage modulo
smaller weights. These equations give
\[
\begin{array}{c|rrrrrr}
 j&1&2&3&4&5&6\\ \hline
 \dim Q_j&546&84&1491&70&560&384\\
 \dim Q_j^{\Sigma_6}&6&1&9&1&4&2\\
 \dim Q_j^{\GL_6}&0&0&1&0&0&0.
\end{array}
\]
We display the polynomials determining the nonzero graded invariant
and its lift. In the third weight quotient, the nine independent
classes
\[
 Q_3^{\Sigma_6}
 =\operatorname{span}_{\F}
 \{[\widetilde q_1]_{\omega^*_{(3)}},
   [\widetilde q_2]_{\omega^*_{(3)}},\ldots,
   [\widetilde q_9]_{\omega^*_{(3)}}\}
\]
are represented by the following polynomials, using
Definition~\ref{def:monomial-quasisymmetric}.

\[
 \widetilde q_i=\sum_{\mathbf a\in\mathcal Q_i}M_{\mathbf a}^{(6)}
 \qquad(1\leq i\leq9),
\]
where the coefficient sets consist of the following positive compositions:
\begin{align*}
\mathcal Q_{1}&=\{(1,1,6,3,6),(1,1,6,6,3),(1,2,3,5,6),(1,2,3,6,5),(3,3,3,4,4),(3,3,4,3,4),\\
&\qquad (3,3,4,4,3)\},\\[1mm]
\mathcal Q_{2}&=\{(1,1,1,6,2,6),(1,1,1,6,6,2),(1,1,2,4,3,6),(1,1,2,4,6,3),(1,1,2,6,3,4),\\
&\qquad (1,1,2,6,4,3),(1,1,6,1,2,6),(1,1,6,1,6,2),(1,1,6,2,3,4),(1,1,6,2,4,3),\\
&\qquad (1,1,6,3,2,4),(1,1,6,6,1,2),(1,2,1,2,5,6),(1,2,1,2,6,5),(1,2,1,3,4,6),\\
&\qquad (1,2,1,3,6,4),(1,2,1,4,3,6),(1,2,1,4,6,3),(1,2,2,3,4,5),(1,2,2,3,5,4),\\
&\qquad (1,2,3,1,4,6),(1,2,3,1,6,4),(1,2,3,2,4,5),(1,2,3,2,5,4),(1,2,3,3,4,4),\\
&\qquad (1,2,3,4,3,4),(1,2,3,4,4,3),(1,2,3,5,2,4),(1,2,3,6,1,4),(1,2,4,1,3,6),\\
&\qquad (1,2,4,1,6,3),(1,2,4,3,3,4),(1,2,4,3,4,3),(1,3,2,1,4,6),(1,3,2,1,6,4),\\
&\qquad (1,3,2,2,4,5),(1,3,2,2,5,4),(1,3,2,3,4,4),(1,3,2,4,3,4),(1,3,2,4,4,3),\\
&\qquad (1,3,2,5,2,4),(1,3,2,6,1,4),(1,3,3,2,4,4),(1,3,3,4,4,2),(1,3,6,1,2,4),\\
&\qquad (1,3,6,1,4,2),(1,3,6,4,1,2),(1,6,1,1,2,6),(1,6,1,1,6,2),(1,6,1,2,3,4),\\
&\qquad (1,6,1,2,4,3),(1,6,1,3,2,4),(1,6,1,6,1,2),(1,6,3,1,2,4),(1,6,3,1,4,2),\\
&\qquad (1,6,3,4,1,2),(3,1,1,2,4,6),(3,1,1,2,6,4),(3,1,1,4,2,6),(3,1,1,4,6,2),\\
&\qquad (3,1,1,6,2,4),(3,1,1,6,4,2),(3,1,2,1,4,6),(3,1,2,1,6,4),(3,1,2,2,4,5),\\
&\qquad (3,1,2,2,5,4),(3,1,2,3,4,4),(3,1,2,4,3,4),(3,1,2,4,4,3),(3,1,2,5,2,4),\\
&\qquad (3,1,2,6,1,4),(3,1,3,2,4,4),(3,1,3,4,2,4),(3,1,3,4,4,2),(3,1,4,1,2,6),\\
&\qquad (3,1,4,1,6,2),(3,1,4,2,3,4),(3,1,4,2,4,3),(3,1,4,3,2,4),(3,1,4,6,1,2),\\
&\qquad (3,3,1,2,4,4),(3,3,1,4,2,4),(3,3,1,4,4,2),(3,3,4,1,2,4),(3,3,4,1,4,2),\\
&\qquad (3,3,4,4,1,2),(3,4,1,1,2,6),(3,4,1,1,6,2),(3,4,1,2,3,4),(3,4,1,2,4,3),\\
&\qquad (3,4,1,3,2,4),(3,4,1,6,1,2),(3,4,3,1,2,4),(3,4,3,1,4,2),(3,4,3,4,1,2)\},\\[1mm]
\mathcal Q_{3}&=\{(1,1,3,6,6),(1,2,3,5,6),(1,2,3,6,5),(1,3,1,6,6),(1,3,2,5,6),(1,3,2,6,5),\\
&\qquad (1,3,5,2,6),(1,3,5,6,2),(1,3,6,1,6),(1,3,6,2,5),(1,3,6,5,2),(1,3,6,6,1),\\
&\qquad (3,1,1,6,6),(3,1,2,5,6),(3,1,2,6,5),(3,1,5,2,6),(3,1,5,6,2),(3,1,6,1,6),\\
&\qquad (3,1,6,2,5),(3,1,6,5,2),(3,1,6,6,1),(3,3,3,4,4),(3,3,5,2,4),(3,3,5,4,2),\\
&\qquad (3,5,1,2,6),(3,5,1,6,2),(3,5,2,1,6),(3,5,2,2,5),(3,5,2,5,2),(3,5,2,6,1),\\
&\qquad (3,5,3,2,4),(3,5,3,4,2),(3,5,6,1,2),(3,5,6,2,1)\},\\[1mm]
\mathcal Q_{4}&=\{(3,3,5,6),(3,5,3,6),(3,5,6,3)\},\\[1mm]
\mathcal Q_{5}&=\{(1,1,2,4,2,7),(1,1,2,4,7,2),(1,1,2,7,4,2),(1,1,7,2,4,2),(1,2,1,2,4,7),\\
&\qquad (1,2,1,2,7,4),(1,2,1,4,2,7),(1,2,1,4,7,2),(1,2,1,7,2,4),(1,2,1,7,4,2),\\
&\qquad (1,2,4,1,2,7),(1,2,4,1,7,2),(1,2,4,7,1,2),(1,2,7,1,2,4),(1,2,7,1,4,2),\\
&\qquad (1,2,7,4,1,2),(1,7,1,2,4,2),(1,7,2,1,2,4),(1,7,2,1,4,2),(1,7,2,4,1,2),\\
&\qquad (7,1,1,2,4,2),(7,1,2,1,2,4),(7,1,2,1,4,2),(7,1,2,4,1,2)\},\\[1mm]
\mathcal Q_{6}&=\{(1,1,2,6,7),(1,1,2,7,6),(1,1,6,2,7),(1,1,6,7,2),(1,1,7,2,6),(1,1,7,6,2),\\
&\qquad (1,2,3,4,7),(1,2,3,7,4),(1,2,4,3,7),(1,2,4,7,3),(1,2,7,3,4),(1,2,7,4,3),\\
&\qquad (1,3,2,4,7),(1,3,2,7,4),(1,3,7,2,4),(1,6,1,2,7),(1,6,1,7,2),(1,6,7,1,2),\\
&\qquad (1,7,1,2,6),(1,7,1,6,2),(1,7,2,3,4),(1,7,2,4,3),(1,7,3,2,4),(1,7,6,1,2),\\
&\qquad (3,1,2,4,7),(3,1,2,7,4),(3,1,4,2,7),(3,1,4,7,2),(3,1,7,2,4),(3,1,7,4,2),\\
&\qquad (3,4,1,2,7),(3,4,1,7,2),(3,4,7,1,2),(3,7,1,2,4),(3,7,1,4,2),(3,7,4,1,2),\\
&\qquad (7,1,1,2,6),(7,1,1,6,2),(7,1,2,3,4),(7,1,2,4,3),(7,1,3,2,4),(7,1,6,1,2),\\
&\qquad (7,3,1,2,4),(7,3,1,4,2),(7,3,4,1,2)\},\\[1mm]
\mathcal Q_{7}&=\{(1,6,3,7),(1,6,7,3),(1,7,6,3),(3,1,6,7),(3,1,7,6),(3,3,4,7),(3,3,7,4),\\
&\qquad (3,5,2,7),(3,5,7,2),(3,7,1,6),(3,7,3,4),(3,7,5,2),(7,1,6,3),(7,3,1,6),\\
&\qquad (7,3,3,4),(7,3,5,2)\},\\[1mm]
\mathcal Q_{8}&=\{(1,2,7,7),(1,7,2,7),(1,7,7,2),(7,1,2,7),(7,1,7,2),(7,7,1,2)\},\\[1mm]
\mathcal Q_{9}&=\{(3,7,7),(7,3,7),(7,7,3)\}.
\end{align*}

If $[g]_{\omega^*_{(3)}}\in Q_3^{\GL_6}$, write
\[
 g\equiv_{\omega^*_{(3)}}\sum_{i=1}^{9}\gamma_i\widetilde q_i.
\]
The transvection equation
$\sigma_6(g)\equiv_{\omega^*_{(3)}}g$ is equivalent to
$\gamma_1=\gamma_2$ and $\gamma_i=0$ for $3\leq i\leq9$.
Consequently
\[
 Q_3^{\GL_6}
 =\F\{[\widetilde q_1+\widetilde q_2]_{\omega^*_{(3)}}\}.
\]
This class is nonzero because the nine displayed symmetric classes
are independent.

We now pass from the associated weight quotients to $M$.
For each $j$, the kernel of
$F_j^{\GL_6}\longrightarrow Q_j^{\GL_6}$ is
$F_{j-1}^{\GL_6}$. Therefore
\[
 \dim F_j^{\GL_6}
 \leq\dim F_{j-1}^{\GL_6}+\dim Q_j^{\GL_6},
 \qquad
 \dim M^{\GL_6}\leq1.
\]
Moreover, a $\GL_6$-invariant class in $M$ lies in $F_3$: its
image in $Q_6$ is zero, hence it lies in $F_5$, and the same
argument for $Q_5$ and $Q_4$ puts it in $F_3$. Its image in
$Q_3$ is a multiple of the class just found. Thus, if
$[h]\in M^{\GL_6}$, then
\[
 h\equiv \xi(\widetilde q_1+\widetilde q_2)
       +\sum_{t\in\mathscr B(\omega^*_{(1)})
                       \cup\mathscr B(\omega^*_{(2)})}\xi_t t,
 \qquad \xi,\xi_t\in\F,
\]
where $\mathscr B(\omega^*_{(i)})$ denotes the ordered admissible
monomial representatives of the indicated weight quotient.

To determine the necessary lower-weight terms, put
$r=\widetilde q_0+\widetilde q_1+\widetilde q_2$ and
\[
 W=\operatorname{span}_{\F}
       \{[r],[\widetilde p_1],\ldots,[\widetilde p_{12}]\}
 \subseteq F_3,
\]
using the polynomials displayed below. We will show that the
permutation equations force every such $h$ into this span, so
that
\[
 h\equiv\xi(\widetilde q_0+\widetilde q_1+\widetilde q_2)
                  +\sum_{j=1}^{12}\xi_j\widetilde p_j.
\]
The lower-weight representatives are

\[
 \widetilde q_0=\sum_{\mathbf a\in\mathcal Q_0}M_{\mathbf a}^{(6)},
 \qquad
 \widetilde p_j=\sum_{\mathbf a\in\mathcal P_j}M_{\mathbf a}^{(6)}
 \quad(1\leq j\leq12),
\]
where
\begin{align*}
\mathcal Q_{0}&=\{(1,1,1,2,4,8),(1,1,3,4,4,4),(1,2,4,1,4,5),(1,2,4,1,5,4),(1,2,5,4,1,4),\\
&\qquad (1,3,1,4,4,4),(1,3,4,4,1,4),(3,1,1,4,4,4),(3,1,4,4,1,4)\},\\[1mm]
\mathcal P_{1}&=\{(3,5,9)\},\\[1mm]
\mathcal P_{2}&=\{(1,2,1,1,12),(1,2,1,12,1),(1,2,12,1,1)\},\\[1mm]
\mathcal P_{3}&=\{(1,1,2,1,12),(1,1,2,12,1)\},\\[1mm]
\mathcal P_{4}&=\{(1,2,1,4,9),(1,2,1,5,8),(1,2,4,1,9),(1,2,4,9,1),(1,2,5,1,8),(1,2,5,8,1),\\
&\qquad (1,3,4,1,8),(1,3,4,8,1),(3,1,4,1,8),(3,1,4,8,1)\},\\[1mm]
\mathcal P_{5}&=\{(1,2,5,4,5),(1,2,5,5,4),(1,3,4,4,5),(1,3,4,5,4),(1,3,5,4,4),(3,1,4,4,5),\\
&\qquad (3,1,4,5,4),(3,1,5,4,4),(3,5,1,4,4)\},\\[1mm]
\mathcal P_{6}&=\{(1,1,1,2,12)\},\\[1mm]
\mathcal P_{7}&=\{(1,1,3,4,8),(1,3,1,4,8),(3,1,1,4,8)\},\\[1mm]
\mathcal P_{8}&=\{(1,3,13),(3,1,13),(3,13,1)\},\\[1mm]
\mathcal P_{9}&=\{(1,2,4,5,5)\},\\[1mm]
\mathcal P_{10}&=\{(1,1,15),(1,15,1),(15,1,1)\},\\[1mm]
\mathcal P_{11}&=\{(1,1,2,4,9),(1,1,2,5,8)\},\\[1mm]
\mathcal P_{12}&=\{(1,1,1,14),(1,1,14,1),(1,3,1,12),(1,3,12,1),(3,1,1,12),(3,1,12,1),(3,5,1,8),\\
&\qquad (3,5,8,1)\}.
\end{align*}

The classes $[\widetilde p_1],\ldots,[\widetilde p_{12}]$ lie in
$F_2$ and are independent in $M$. The class of $r$ in $Q_3$ is
the nonzero class of $\widetilde q_1+\widetilde q_2$. Hence the
thirteen displayed classes form a basis of $W$. For an element
\[
 w=\xi[r]+\sum_{j=1}^{12}\xi_j[\widetilde p_j]\in W,
\]
the five equations $(\sigma_d-1)w=0$, $1\leq d\leq5$, in the
full quotient $M$ are equivalent to
\begin{equation}\label{eq:rank6-17-sigma-conditions}
\begin{aligned}
 \xi_4&=\xi_2+\xi_3,&
 \xi_6&=\xi_3+\xi_5,&
 \xi_7&=\xi_2+\xi_3+\xi_5,\\
 \xi_9&=\xi+\xi_5,&
 \xi_{11}&=\xi+\xi_2+\xi_3+\xi_5.
\end{aligned}
\end{equation}
Here the coefficient reductions are taken in the full cohit basis,
so lower-weight terms are retained. The equations express
$\xi_4,\xi_6,\xi_7,\xi_9,\xi_{11}$ in terms of the other eight
coefficients and therefore have rank five. In particular,
$\dim W^{\Sigma_6}=8$, and the subspace obtained by setting
$\xi=0$ has dimension seven and lies in $F_2^{\Sigma_6}$.
The same filtration argument as above gives
\[
 \dim F_2^{\Sigma_6}
 \leq\dim Q_1^{\Sigma_6}+\dim Q_2^{\Sigma_6}=6+1=7.
\]
Consequently this seven-dimensional subspace is all of
$F_2^{\Sigma_6}$.

The coefficients $\xi=\xi_9=\xi_{11}=1$ and all other
$\xi_j=0$ satisfy \eqref{eq:rank6-17-sigma-conditions}.
Thus $[r+\widetilde p_9+\widetilde p_{11}]$ is a symmetric
invariant lifting
$[\widetilde q_1+\widetilde q_2]_{\omega^*_{(3)}}$.
If $[h]\in M^{\GL_6}$ has this graded component multiplied
by $\xi$, then
\[
 [h]+\xi[r+\widetilde p_9+\widetilde p_{11}]
 \in F_2^{\Sigma_6}\subseteq W.
\]
This proves the claimed expression for $h$ in $W$ without
assuming that the individual $\widetilde p_j$ are symmetric
invariants.

On $W$, the transvection equation $(\sigma_6-1)w=0$ has precisely
the solutions
\[
 \xi_5=\xi_6=\xi_7=\xi_{12}=\xi,
 \qquad
 \xi_j=0\quad(j\notin\{5,6,7,12\}).
\]
These coefficients also satisfy
\eqref{eq:rank6-17-sigma-conditions}. Since
$\sigma_1,\ldots,\sigma_6$ generate $\GL_6$, the polynomial
\[
 q=\sum_{i=0}^{2}\widetilde q_i
       +\widetilde p_5+\widetilde p_6
       +\widetilde p_7+\widetilde p_{12}
\]
represents a $\GL_6$-invariant class in $M$. Its image in $Q_3$
is $[\widetilde q_1+\widetilde q_2]_{\omega^*_{(3)}}\ne0$,
so $[q]\ne0$. Every invariant $[h]$ is its scalar multiple.
Therefore
\[
 ((QP_6)_{17})^{\GL_6}=\F\{[q]\},
 \qquad \dim ((QP_6)_{17})^{\GL_6}=1.
\]
The displayed expression for $q$ contains $344$ distinct monomials.
\end{proof}

We are now in a position to prove Theorem~\ref{dlc2}.

\begin{proof}[Proof of Theorem~\ref{dlc2}]
Finite-dimensional duality gives
\[
 \dim_{\F}\T_{6,17}=1.
\]
The surjection onto the one-dimensional Ext group described in
the Introduction is therefore an isomorphism.
\end{proof}

\subsection{Proof of Theorem \ref{dlc3}}

We first determine the full invariant space in homology degree $40$,
then construct its dual coinvariants and compute their transfer images.
The quotient and invariant calculations are recorded in the
\texttt{OSCAR} output and in the exact verification data described in
Appendix~\ref{app:tr6-40-certificates}. The Python/C++ verification
of those data is distinct from the original \texttt{OSCAR} computation.

We are now in a position to prove Theorem~\ref{dlc3}.
\begin{proof}
The calculation takes place in the full quotient $(QP_6)_{40}$.
Since $\mu(40)=4$, monomials supported on fewer than four variables
are hit. Steenrod operations preserve monomial support, so the
quotient is the vector-space direct sum of its positive-support
quotients over all supports of sizes $4$, $5$, and $6$.
The minimal spike has exponents $(31,7,1,1,0,0)$ and binary
weight $(4,2,2,1,1)$. After discarding the lower-weight monomials
by Singer's criterion, the exact quotient matrices give
\[
\begin{array}{c|rrr}
 \text{support size}&4&5&6\\ \hline
 \text{retained monomials}&900&25000&309189\\
 \text{hit rank}&774&23583&295712\\
 \text{positive cohit dimension}&126&1417&13477
\end{array}
\]
The difference between the retained monomial count and the hit
rank is the positive cohit dimension in each column. The entry
formula, order, and projection checks for these finite matrices are
specified in Appendix~\ref{app:rank6-quotient-coordinates}. It follows
that
\[
 \dim(QP_6)_{40}=\binom64\,126+\binom65\,1417+13477=23869.
\]

The positive-support quotients in ranks $4$, $5$, and $6$ have
symmetric fixed dimensions $14$, $23$, and $63$, respectively.
A symmetric invariant in the full quotient is determined by its
restriction to one support of each size. The restriction must be
invariant under the permutations of the chosen support; conversely,
summing its translates over the distinct supports produces a
well-defined symmetric invariant. These constructions are inverse,
so
\[
 \dim((QP_6)_{40})^{\Sigma_6}=14+23+63=100.
\]
On this $100$-dimensional space, the equation for the transvection
$x_1\mapsto x_1+x_2$ has rank $98$. Since the adjacent
transpositions together with this transvection generate $\GL_6$,
the full fixed space has dimension
\begin{equation}\label{eq:rank6-degree40-fixed-dimension}
 \dim((QP_6)_{40})^{\GL_6}=100-98=2.
\end{equation}
All these fixed-space equations are imposed in the full quotient.
No equivariant splitting of a Kameko sequence or a weight filtration
is used.

We now give two explicit invariant representatives and prove their
independence by primitive pairings. Let $\zeta\in(P_6)_{40}$ be the
$70$-term polynomial given in full in
Appendix~\ref{app:rank6-zeta-polynomial}. Every term has weight
$(4,2,2,1,1)$.

Let $\pi_{40}$ denote the full quotient projection defined in
Appendix~\ref{app:tr6-40-certificates}. Direct substitution in the
full quotient gives
\[
 \pi_{40}(\zeta)\ne0,\qquad
 \pi_{40}(\sigma_d(\zeta)+\zeta)=0\quad(1\leq d\leq6).
\]
Here the first five substitutions are the adjacent transpositions,
and $\sigma_6$ sends $x_1$ to $x_1+x_2$.

Let $q\in(P_6)_{17}$ be the $344$-term polynomial defined in the
proof of Proposition~\ref{mdbt2}. Applying the polynomial map
$\Phi_6(f)=x_1x_2x_3x_4x_5x_6f^2$ from the Introduction, define
\begin{equation}\label{eq:rank6-eta-polynomial}
 \eta=\Phi_6(q)+\widetilde{\zeta},
\end{equation}
where $\widetilde{\zeta}\in(P_6)_{40}$ is the $4870$-term
correction polynomial given in full in
Appendix~\ref{app:rank6-correction-polynomial}.

Every monomial of $\widetilde{\zeta}$ has an even exponent,
whereas every monomial of $\Phi_6(q)$ has all exponents odd.
Their supports are disjoint, and $\eta$ has $344+4870=5214$ terms.
The full quotient equations verify
\[
 \pi_{40}(\sigma_d(\eta)+\eta)=0\qquad(1\leq d\leq6).
\]
Thus both $[\zeta]$ and $[\eta]$ belong to the two-dimensional
fixed space. Their basis property will follow from the pairings
below. Already, finite-dimensional duality and
\eqref{eq:rank6-degree40-fixed-dimension} give
\[
 \dim\T_{6,40}=2.
\]

\subsubsection*{Dual representatives in degree $40$}

We construct primitives which pair nondegenerately with the two
invariant classes, using the pairing from Section~\ref{s22}.

Let $\mathcal B_+$ be the ordered set of monomial representatives used
for the computed basis of $\big((QP_6)^{>0}\big)_{40}$, and let
\[
 \pi_+:\big((P_6)^{>0}\big)_{40}\longrightarrow
          \operatorname{span}_{\F}\mathcal B_+
\]
be the corresponding quotient projection. This is the
$13477$-coordinate projection specified in
Appendix~\ref{app:tr6-40-certificates}; it satisfies $\pi_+(b)=b$
for $b\in\mathcal B_+$ and annihilates the hit subspace. In particular,
\[
 b_*=x_1^3x_2^3x_3^5x_4^{12}x_5^{16}x_6\in\mathcal B_+.
\]
For an exponent tuple $e=(e_1,\ldots,e_6)$, abbreviate
$x^e=x_1^{e_1}\cdots x_6^{e_6}$ and
$a^{(e)}=a_1^{(e_1)}\cdots a_6^{(e_6)}$. Define
\begin{equation}\label{eq:tr6-40-U-coefficients}
 U=\sum_{\substack{e_1+\cdots+e_6=40\\e_1,\ldots,e_6>0}}
       \operatorname{coeff}_{b_*}\bigl(\pi_+(x^e)\bigr)a^{(e)},
\end{equation}
The coefficient table for $U$ has $28704$
nonzero entries.

For $f\in\big((P_6)^{>0}\big)_{40-r}$ and $r>0$, the defining
projection gives
\[
 \langle \Sq_*^rU,f\rangle
   =\langle U,\Sq^rf\rangle
   =\operatorname{coeff}_{b_*}\bigl(\pi_+(\Sq^rf)\bigr)=0.
\]
For $f\in\big((P_6)^0\big)_{40-r}$, the same pairing is zero because
$(P_6)^0$ is an $\mathscr A$-submodule and $U$ is supported on positive
exponent tuples. The decomposition recalled in Section~\ref{s22}
therefore gives $U\in(\mathscr D_6)_{40}$.

The projection defining $U$ is fixed solely by the hit relations and
the monomial order; its construction does not involve $\eta$.
The polynomial $\eta$ was independently fixed by
\eqref{eq:rank6-eta-polynomial} and the explicit coefficient lists.

Let $p\in(\mathscr D_4)_{33}$ be the $62$-term primitive specified
by the coefficient array in Appendix~\ref{app:tr6-40-certificates}.
These are the coefficients of the preimage of $p_0$ in
\cite[pp.~14--15]{Phuc2025}, written in the variable order
$a_1,a_2,a_3,a_4$. Put
\begin{equation}\label{eq:tr6-40-V}
 V=a_1^{(0)}a_2^{(7)}p(a_3,a_4,a_5,a_6).
\end{equation}
Its degree is $0+7+33=40$. The factors $a_1^{(0)}$, $a_2^{(7)}$,
and $p$ are annihilated by positive squares, so the Cartan formula
gives $V\in(\mathscr D_6)_{40}$.

Direct evaluation of the coefficient tables yields
\begin{equation}\label{eq:tr6-40-UV-pairings}
 \begin{pmatrix}
 \langle U,\zeta\rangle&\langle U,\eta\rangle\\
 \langle V,\zeta\rangle&\langle V,\eta\rangle
 \end{pmatrix}
 =\begin{pmatrix}1&1\\0&1\end{pmatrix}.
\end{equation}
The determinant of this matrix is one. If
$\alpha[\zeta]+\beta[\eta]=0$, pairing with $V$ gives $\beta=0$,
and then pairing with $U$ gives $\alpha=0$. Hence
\[
 ((QP_6)_{40})^{\GL_6}=\F\{[\zeta],[\eta]\}
\]
by \eqref{eq:rank6-degree40-fixed-dimension}.
The constructions of $U$ and $V$ are independent of the choice of
invariant representatives. The same nonsingular pairing matrix
therefore characterizes the normalization of $[\eta]$ by
\begin{equation}\label{eq:rank6-eta-normalization}
 \langle U,\eta\rangle=1,\qquad\langle V,\eta\rangle=1.
\end{equation}
These are evaluations of the already specified coefficients.
Consequently, setting
\begin{equation}\label{eq:tr6-40-dual-representatives}
 u_\zeta=U+V,\qquad u_\eta=V,
\end{equation}
we obtain
\begin{equation}\label{eq:tr6-40-dual-pairings}
 \begin{pmatrix}
 \langle u_\zeta,\zeta\rangle&\langle u_\zeta,\eta\rangle\\
 \langle u_\eta,\zeta\rangle&\langle u_\eta,\eta\rangle
 \end{pmatrix}
 =\begin{pmatrix}1&0\\0&1\end{pmatrix}.
\end{equation}
Evaluation against an invariant cohit class descends to the
primitive coinvariants. Indeed, primitiveness makes the pairing
independent of adding a hit to the polynomial, and for
$z\in\mathscr D_6$, $g\in\GL_6$, and $[f]\in((QP_6)_{40})^{\GL_6}$,
\[
 \langle gz+z,f\rangle
   =\langle z,g^{-1}f+f\rangle=0.
\]
The displayed identity matrix therefore proves nonzero coinvariance,
not only linear independence of the divided-power polynomials.
Thus, under the duality in \eqref{eq:transfer-domain},
\begin{equation}\label{eq:tr6-40-dual-basis}
 ([\zeta])^*=[U+V],\qquad ([\eta])^*=[V]
 \quad\text{in }\T_{6,40}.
\end{equation}
These classes form a basis since $\dim\T_{6,40} =2$. Every monomial
of $U$ has positive first exponent, whereas every monomial of $V$
has first exponent zero. Hence $u_\zeta$ has $28766$ terms and
$u_\eta$ has $62$ terms. Their complete divided-power expansions,
the coefficients of $p$, and the independent checks of their positive
down squares are recorded in Appendix~\ref{app:tr6-40-certificates}.

\subsubsection*{The two transfer images}

Applying the recursion for $\psi_k$ in Section~\ref{s22} to the
specified polynomial $p$, and reducing by \eqref{ctlamda1}, gives
\begin{equation}\label{eq:tr6-40-p0}
 \psi_4(p)=c_{p_0}
   =\lambda_7^2\lambda_5\lambda_{14}
    +\lambda_7^2\lambda_9\lambda_{10}
    +\lambda_7\lambda_{11}\lambda_9\lambda_6,
 \qquad [c_{p_0}]=p_0.
\end{equation}
The named-class identification follows directly from
\cite[equation~(1.1)(7)]{Lin0}: reversing the order of each word
in Lin's representative, to pass to the convention of
Section~\ref{s22}, gives the displayed $c_{p_0}$. Direct
differentiation also gives $\delta c_{p_0}=0$.
The two tails $a_2^{(7)}p(a_3,a_4,a_5,a_6)$ and
$p(a_3,a_4,a_5,a_6)$ are annihilated by positive squares. Thus only
the zero-square term survives in the first two applications of the
recursion, and
\begin{equation}\label{eq:tr6-40-eta-chain}
\psi_6(u_\eta)
 =\lambda_0\psi_5\!\left(a_2^{(7)}p(a_3,a_4,a_5,a_6)\right)
 =\lambda_0\lambda_7\psi_4(p)
   =\lambda_0\lambda_7c_{p_0}
   =:c_\eta.
\end{equation}
Explicitly,
\[c_\eta=
 \lambda_0\lambda_7^3\lambda_5\lambda_{14}
 +\lambda_0\lambda_7^3\lambda_9\lambda_{10}
 +\lambda_0\lambda_7^2\lambda_{11}\lambda_9\lambda_6.
\]
Since $[\lambda_0]=h_0$ and $[\lambda_7]=h_3$, this gives
\[\Tr_6\bigl(([\eta])^*\bigr)
   =[\psi_6(u_\eta)]
   =[\lambda_0\lambda_7c_{p_0}]
   =h_0h_3p_0.
\]

For $U$, the recursion gives $929$ admissible lambda monomials.
The coefficient calculation produces a specified element
$B\in\Lambda^{5,41}$, with $1749$ admissible monomials, satisfying
\begin{equation}\label{eq:tr6-40-boundary-identity}
 \psi_6(U)+c_\eta=\delta B.
\end{equation}
The complete coefficient table of $B$ is given in
Appendix~\ref{app:tr6-40-certificates}. To state the check explicitly,
let $\mathcal E_U$ be the exponent table of $U$, let $\mathcal J_B$
be the admissible-word table of $B$, and write $\operatorname{NF}$
for reduction by \eqref{ctlamda1}. Substitution into
\eqref{ctlamda2} verifies
\begin{equation}\label{eq:tr6-40-expanded-certificate-rule}
\begin{aligned}
 &\sum_{e\in\mathcal E_U}\psi_6(a^{(e)})+c_\eta\\
 &\quad=
 \sum_{(j_1,\ldots,j_5)\in\mathcal J_B}
 \sum_{t=1}^5\sum_{r\geq1}
 \binom{j_t-r}{r}\,
 \operatorname{NF}\!\left(
 \lambda_{j_1}\cdots\lambda_{j_{t-1}}
 \lambda_{r-1}\lambda_{j_t-r}
 \lambda_{j_{t+1}}\cdots\lambda_{j_5}\right).
\end{aligned}
\end{equation}
Both sides reduce to the same $932$ admissible monomials. The identity
is checked independently using rightmost inadmissible-pair reduction
and ordinary integer binomial coefficients, rather than the leftmost
reduction used to construct the certificate.

Combining \eqref{eq:tr6-40-dual-representatives},
\eqref{eq:tr6-40-eta-chain}, and
\eqref{eq:tr6-40-boundary-identity}, we obtain
\[
\begin{aligned}
 \psi_6(u_\zeta)
   &=\psi_6(U)+\psi_6(V)\\
   &=(\delta B+c_\eta)+c_\eta\\
   &=\delta B.
\end{aligned}
\]
Therefore
\[\Tr_6\bigl(([\zeta])^*\bigr)
   =[\psi_6(u_\zeta)]=[\delta B]=0.
\]
The chain $\psi_6(u_\zeta)$ is nonzero, but the specified $B$
exhibits it as a boundary.

\subsubsection*{Exclusion of \texorpdfstring{$h_5Ph_1$}{h5Ph1} from the image}

To distinguish $h_5Ph_1$ from the image of the two basis elements,
set
\begin{align*}
 c_P&= \lambda_1^3\lambda_4\lambda_2
       +\lambda_1^2\lambda_4\lambda_2\lambda_1
       +\lambda_1\lambda_2\lambda_1^2\lambda_4
      +\lambda_1\lambda_2^4
       +\lambda_1\lambda_4\lambda_2\lambda_1^2,\\
y&=c_P\lambda_{31}.
\end{align*}
The calculation in $\Lambda^{5,9}$ gives dimension $79$, outgoing
differential rank $42$, and incoming differential rank $36$.
Moreover, $\delta c_P=0$ and adjoining $c_P$ to the incoming
differential matrix raises its rank from $36$ to $37$. Hence
$H^{5,9}(\Lambda)$ is one-dimensional and $[c_P]\ne0$.
To identify the conventional name of this class, put
\[
\begin{aligned}
 r_P={}&\lambda_7\lambda_0^3\lambda_2\\
 &+(\lambda_1^2\lambda_4\lambda_2
       +\lambda_1\lambda_4\lambda_2\lambda_1
       +\lambda_4\lambda_1^2\lambda_2)\lambda_1.
\end{aligned}
\]
Hung, Quynh, and Tuan identify $[r_P]=Ph_1$ in
\cite[Theorem~2.1(1)]{HQT2014}, using the same opposite lambda
algebra as the present paper. Reduction by \eqref{ctlamda1} and
direct application of \eqref{ctlamda2} give the exact identity
\[
 r_P+c_P
   =\delta(\lambda_3\lambda_2\lambda_1\lambda_4
               +\lambda_3\lambda_2\lambda_3\lambda_2).
\]
Thus $[c_P]=Ph_1$. Since $\delta\lambda_{31}=0$, the product
$y=c_P\lambda_{31}$ is a cycle representing $h_5Ph_1$.

Let $D$ be the complete matrix of
$\delta:\Lambda^{5,41}\to\Lambda^{6,40}$ in the admissible bases.
Its source and target dimensions are $15665$ and $65363$,
respectively. Exact elimination gives
\begin{align*}
 \operatorname{rank}D&=13124,\\
 \operatorname{rank}[D\mid c_\eta]&=13125,\\
 \operatorname{rank}[D\mid c_\eta\mid y]&=13126,
\end{align*}
where $c_\eta$ and $y$ stand for their coordinate columns. Both
columns represent cycles: $c_\eta=\psi_6(V)$ with $V$ primitive,
and $\delta y=0$ as proved above. The first rank increase therefore
shows $[c_\eta]\ne0$, while the second shows
$[y]\notin\langle[c_\eta]\rangle$. The matrix $D$ contains all
incoming boundaries in this bidegree.
The coefficient records also specify a linear functional
$\ell:\Lambda^{6,40}\to\F$, supported on $175$ admissible
words, for which
\begin{equation}\label{eq:tr6-40-separating-functional}
 \ell(\delta\lambda^J)=0
 \quad\text{for every admissible }\lambda^J\in\Lambda^{5,41},
 \qquad \ell(c_\eta)=0,\quad\ell(y)=1.
\end{equation}
All $15665$ boundary equations are checked; the full coefficient
table of $\ell$ is included in
Appendix~\ref{app:tr6-40-certificates}.

Every $\xi\in \T_{6,40}$ has a unique expression
\[
 \xi=\alpha([\zeta])^*+\beta([\eta])^*,
 \qquad\alpha,\beta\in\F.
\]
The two transfer calculations therefore give
\[
 \Tr_6(\xi)=\beta h_0h_3p_0.
\]
If $h_5Ph_1$ were in the image, then $y+\beta c_\eta$ would be a
boundary for some $\beta\in\F$. Applying $\ell$ would give
\[
 0=\ell(y+\beta c_\eta)=1+\beta\cdot0=1,
\]
a contradiction. Consequently, in homology degree \(40\),
\[\im\Tr_6=\langle h_0h_3p_0\rangle,\qquad \ker \Tr_6=\langle([\zeta])^*\rangle,\qquad h_5Ph_1\notin\im\Tr_6.
\]
The kernel generator is nonzero by
$\langle u_\zeta,\zeta\rangle=1$. Thus the sixth transfer is neither
injective nor surjective in bidegree $(6,46)$.
\end{proof}

\section{Appendix}\label{s4}

This appendix specifies the quotient coordinates and coefficient
records used in the rank-six proofs and gives the complete
degree-$40$ expansions of $\zeta$ and $\widetilde\zeta$ in
Subsections~\ref{app:rank6-zeta-polynomial}
and~\ref{app:rank6-correction-polynomial}. It also distinguishes the
original \texttt{OSCAR} output from the subsequent verification of
the quotient, invariant, primitive, and lambda-algebra calculations.
The \texttt{OSCAR} implementation is available at
\url{https://github.com/phucdv2018/Code_OSCAR_Compute_QPk_and_invariants/tree/V1.0.2}
and is archived at
\doiurl{https://doi.org/10.5281/zenodo.17796368}.
The recorded output, including the degree-$40$ calculation, is available at
\doiurl{https://doi.org/10.5281/zenodo.17773558}, in the file
\path{Output_Degrees_17_and_40_6_variables.zip}.

The degree-$40$ call in the \texttt{OSCAR} source is
\begin{verbatim}
ultra_sparse_bitpacked_main(6, 40)
\end{verbatim}
The explicit coefficient and verification records used below are
supplied by the separate archive
\doilink{https://doi.org/10.5281/zenodo.22868522}
{10.5281/zenodo.22868522}. The verification described here uses
that archive's Python/C++ programs; it does not assert that a new
\texttt{OSCAR} execution was performed.

\subsection{Exact quotient coordinates and invariant equations}
\label{app:rank6-quotient-coordinates}

The following conventions specify the projections used in the
degree-$40$ proof independently of the invariant representatives.
For a tuple $e=(e_1,\ldots,e_k)$ of nonnegative integers, write
$|e|=e_1+\cdots+e_k$ and $x^e=x_1^{e_1}\cdots x_k^{e_k}$.
In each fixed degree, order monomials first by increasing binary
weight in lexicographic order, starting with the lowest binary
digit, and then lexicographically by the exponent tuple.

The degree-$n$ hit subspace is spanned by the columns
$\Sq^r(x^a)$ with $r$ a positive power of two, $2r\leq n$, and
$|a|=n-r$. The coordinate at $x^e$ in such a column is
\begin{equation}\label{eq:appendix-rank6-hit-entry}
 \operatorname{coeff}_{x^e}\bigl(\Sq^r(x^a)\bigr)
 =\begin{cases}
 \displaystyle\prod_{i=1}^{k}\binom{a_i}{e_i-a_i}\pmod2,
       &e_i\geq a_i\text{ for every }i,\\
 0,&\text{otherwise}.
 \end{cases}
\end{equation}
Here $|e|=n$, so the differences $e_i-a_i$ sum to $r$.
The positive squares of power-of-two index generate the Steenrod
action, and instability excludes $r>n-r$. Thus these columns span
the whole hit subspace by the generation argument in Section~\ref{s22}; see also \cite{Walker-Wood}.

Use the greatest nonzero monomial as pivot when eliminating these
columns. The monomials which are not pivots form an ordered quotient
basis. Reducing each monomial unit vector gives its unique expression
in that basis. The resulting projection fixes every basis monomial
and annihilates every hit. The same construction on positive
exponent tuples gives the positive-support projection. Its extension
by zero to monomials of other supports is justified by the Cartan
formula: every nonzero term of a Steenrod operation has the same
support as its input monomial.

In degree $40$, support sizes below four contribute zero because
$\mu(40)=4$. For support sizes $4$, $5$, and $6$, the positive
quotient dimensions are $126$, $1417$, and $13477$. The full
projection $\pi_{40}$ used in the proof is assembled over all
subsets of $\{1,\ldots,6\}$ of those sizes. For coordinate indexing,
order the support sizes as $4,5,6$, order supports of the same size
lexicographically by their increasing lists of indices, and use
the positive monomial basis just specified within each support.
The positive projection for the six-variable support is denoted
by $\pi_+$. Its ordered basis is $\mathcal B_+$.

To compute invariants in the full quotient, form, for each generator
$\sigma_d$ of Section~\ref{s22}, the matrix with columns
\[
 \pi_{40}(\sigma_d(b)+b),
 \qquad b\text{ in the full quotient basis}.
\]
The common nullspace for $1\leq d\leq5$ is the symmetric fixed
space; adjoining $d=6$ gives the general-linear fixed space.
Equivalently, one first forms the symmetric invariants on the
positive quotients, induces them over all supports, and imposes the
transvection equation. These are equations in the full quotient,
so they include every lower-weight correction to an invariant.
They do not assume that the weight filtration splits equivariantly.

The stored projections are also checked directly on every positive
Steenrod square allowed by instability. In rank six and degree
$40$, this checks $1\leq r\leq20$ on $3235491$ positive-support
input monomials. It is stronger than checking only the
power-of-two generators used to construct the quotient. The
projection and fixed-space records reproduce
\[
 \dim(QP_6)_{40}=23869,\qquad
 \dim((QP_6)_{40})^{\Sigma_6}=100,\qquad
 \dim((QP_6)_{40})^{\GL_6}=2.
\]

\subsection{Explicit dual representatives and lambda certificates in degree 40}
\label{app:tr6-40-certificates}

The complete coefficient tables of $U$, $V=u_\eta$,
$u_\zeta=U+V$, the boundary $B$, and the separating functional
$\ell$ are supplied in the archive
\doilink{https://doi.org/10.5281/zenodo.22868522}
{10.5281/zenodo.22868522}. Its downloadable filename is
\begin{center}
\path{Rank6_degree40_computational_data (2).zip}.
\end{center}
Its extracted root is
\path{Rank6_degree40_computational_data/}; all paths below are
relative to that directory. The coefficient document is
\begin{center}
\path{documents/Rank6_degree40_explicit_coefficients.pdf}.
\end{center}
This $201$-page document, entitled \emph{Explicit coefficient records
for the rank-six degree-forty computation}, displays $U$ in
Section~1, pp.~1--160; $V$ in Section~2, pp.~160--161; $B$ in
Section~3, pp.~161--169; and the support of $\ell$ in Section~5,
pp.~170--171. It also gives the auxiliary witness $W$ in Section~4,
$\zeta$ and $\eta$ in Sections~6 and~7, and the rank-four primitive
$p$ in Section~9. These section and page references refer to the
coefficient document.

The files \path{results/coefficients/primitive_u.csv},
\path{results/coefficients/primitive_v.csv}, and
\path{results/coefficients/primitive_dual_zeta.csv} specify
respectively $U$, $V$, and $U+V$. Each row after the header is an
ordered tuple $(e_1,\ldots,e_6)$ with coefficient one, denoting
$a_1^{(e_1)}\cdots a_6^{(e_6)}$; all unlisted coefficients are zero.
Their respective supports contain $28704$, $62$, and $28766$
distinct tuples, each of total degree $40$. The supports of $U$
and $V$ are disjoint because the first exponent is positive for
$U$ and zero for $V$. The coefficient document prints $U$ and $V$
separately and identifies their sum on page~161. The full sum is
listed in \path{results/coefficients/primitive_dual_zeta.csv}, and
\path{validation/coefficient_pdf_match.json} records the
coefficientwise comparisons between the displayed and electronic
records.

The projection $\pi_+$ is stored in
\path{results/hybrid6_40.proj} and read by \path{code/quotient.py}.
The monomial
\[
 b_*=x_1^3x_2^3x_3^5x_4^{12}x_5^{16}x_6
\]
is coordinate $1739$ when the positive quotient basis is numbered
from zero. Extracting this coordinate from each monomial
projection gives exactly the coefficients of $U$ in
\eqref{eq:tr6-40-U-coefficients}. Thus $U$ depends only on the
quotient and its fixed coordinate convention.

The file \path{results/manuscript_polynomials.json} records the
$344$ terms of the polynomial $q$ from the proof of
Proposition~\ref{mdbt2} as \texttt{degree17\_target}.
The entry \texttt{zetatilde} gives the $4870$ terms of
$\widetilde{\zeta}$ displayed in
Appendix~\ref{app:rank6-correction-polynomial}, and
\path{results/coefficients/eta_corrected.csv} gives the $5214$
terms of $\eta=\Phi_6(q)+\widetilde{\zeta}$.
Here $\Phi_6$ is applied to the specified polynomial $q$;
no map induced by $\Phi_6$ on the cohit quotient is assumed.
The all-odd tuples in the coefficient file for $\eta$ are exactly
$(2e_1+1,\ldots,2e_6+1)$ for the tuples $e$ of $q$.
The two coefficient supports are disjoint: the monomials of
$\Phi_6(q)$ have all exponents odd, whereas every monomial of
$\widetilde{\zeta}$ has an even exponent. The archived auxiliary
polynomial \texttt{hzero} is not part of this definition.
The full degree-$40$ quotient verifies invariance of $[\eta]$.
The pairings with the independently defined $U$ and $V$ verify
the normalization \eqref{eq:rank6-eta-normalization}; they are
not used to construct the projection defining $U$ or the
coefficients of $V$.

The four-variable primitive $p$ is the array
\texttt{p0\_primitive} in \path{results/p0_and_other.json}.
Each of its $62$ tuples is interpreted in the order
$a_1,a_2,a_3,a_4$ and has sum $33$. These are the coefficients
of \cite[p.~15]{Phuc2025} in that order; the source prints the
divided-power factors in the reversed order. Inserting the first
two exponents $(0,7)$ gives exactly
\path{results/coefficients/primitive_v.csv}. Applying the dual
Cartan formula to all $62$ terms verifies every positive square
of $p$, and the transfer recursion gives
\eqref{eq:tr6-40-p0}.

The file \path{results/coefficients/boundary_B.csv} gives the
$1749$ admissible five-tuples of $B\in\Lambda^{5,41}$;
\path{results/coefficients/psi_u.csv} gives the $929$ admissible
six-tuples of $\psi_6(U)$. The files
\path{results/coefficients/target_h0h3p0.csv} and
\path{results/coefficients/target_h5Ph1.csv} specify $c_\eta$ and
$y$. A tuple $(j_1,\ldots,j_k)$ denotes the ordered product
$\lambda_{j_1}\cdots\lambda_{j_k}$ in the convention of
Section~\ref{s22}. Every listed coefficient is one and every
unlisted coefficient is zero. In particular, the file for $B$
specifies the boundary in \eqref{eq:tr6-40-boundary-identity}
completely.

For completeness, the same $B$ is determined by a finite elimination
rule. Order the complete admissible bases of $\Lambda^{5,41}$
and $\Lambda^{6,40}$ lexicographically by their subscript tuples.
Process the differential columns in that source order, taking the
greatest nonzero target coordinate as pivot. Retain with each
pivot vector its expression in the original differential columns.
Reduce $\psi_6(U)+c_\eta$ in the resulting pivot dictionary.
Its remainder is zero, and the retained expression gives the
$1749$-term coefficient vector of $B$. Applying
\eqref{ctlamda2} to that vector gives the $932$-term chain
$\psi_6(U)+c_\eta$. This check is also performed with the opposite
choice of inadmissible-pair reduction order.

If $\mathcal J_\ell$ is the set of rows in
\path{results/coefficients/lambda_obstruction.csv}, then
\[
 \ell(\lambda_{i_1}\cdots\lambda_{i_6})=
 \begin{cases}
 1,&(i_1,\ldots,i_6)\in\mathcal J_\ell,\\
 0,&\text{otherwise}.
 \end{cases}
\]
This $175$-row table defines a linear functional on the entire
$65363$-dimensional chain space. Its support sum in Section~5 of
the coefficient document is interpreted by this rule, as a
functional rather than a lambda cycle. Evaluation verifies
$\ell(c_\eta)=0$, $\ell(y)=1$, and
$\ell(\delta\lambda^J)=0$ for every one of the $15665$
admissible source words in $\Lambda^{5,41}$. Thus the certificate
uses the complete incoming boundary space. The augmented matrix
ranks used in the proof establish independence of the two classes
modulo that space; no outgoing rank in bidegree $(6,46)$ is
needed for the nonsurjectivity conclusion.

\subsection{The first degree-40 invariant representative}
\label{app:rank6-zeta-polynomial}

The polynomial $\zeta\in(P_6)_{40}$ used in the proof of
Theorem~\ref{dlc3} has the following complete expansion. It contains
$70$ distinct monomials, each of weight $(4,2,2,1,1)$.
\begin{align*}
\zeta&= x_{1}^{3} x_{2}^{3} x_{3}^{12} x_{4}^{5} x_{5}^{16} x_{6} + x_{1}^{3} x_{2}^{4} x_{3}^{7} x_{4}^{9} x_{5}^{16} x_{6} + x_{1} x_{2}^{6} x_{3}^{7} x_{4}^{9} x_{5}^{16} x_{6} + x_{1}^{3} x_{2}^{3} x_{3}^{5} x_{4}^{12} x_{5}^{16} x_{6} \\
    &\quad + x_{1}^{3} x_{2} x_{3}^{7} x_{4}^{12} x_{5}^{16} x_{6} + x_{1}^{3} x_{2}^{3} x_{3}^{12} x_{4} x_{5}^{20} x_{6} + x_{1} x_{2} x_{3}^{14} x_{4}^{3} x_{5}^{20} x_{6} + x_{1}^{3} x_{2}^{3} x_{3} x_{4}^{12} x_{5}^{20} x_{6} \\
    &\quad + x_{1} x_{2} x_{3}^{14} x_{4} x_{5}^{22} x_{6} + x_{1} x_{2} x_{3} x_{4}^{14} x_{5}^{22} x_{6} + x_{1}^{3} x_{2}^{4} x_{3}^{7} x_{4} x_{5}^{24} x_{6} + x_{1} x_{2}^{6} x_{3}^{7} x_{4} x_{5}^{24} x_{6} \\
    &\quad + x_{1}^{3} x_{2}^{3} x_{3}^{5} x_{4}^{4} x_{5}^{24} x_{6} + x_{1}^{3} x_{2} x_{3}^{7} x_{4}^{4} x_{5}^{24} x_{6} + x_{1}^{3} x_{2}^{3} x_{3}^{4} x_{4}^{5} x_{5}^{24} x_{6} + x_{1}^{3} x_{2}^{4} x_{3} x_{4}^{7} x_{5}^{24} x_{6} \\
    &\quad + x_{1} x_{2}^{6} x_{3} x_{4}^{7} x_{5}^{24} x_{6} + x_{1}^{3} x_{2} x_{3}^{4} x_{4}^{7} x_{5}^{24} x_{6} + x_{1} x_{2} x_{3}^{6} x_{4}^{7} x_{5}^{24} x_{6} + x_{1}^{3} x_{2}^{3} x_{3}^{4} x_{4} x_{5}^{28} x_{6} \\
    &\quad + x_{1} x_{2} x_{3}^{6} x_{4}^{3} x_{5}^{28} x_{6} + x_{1}^{3} x_{2}^{3} x_{3} x_{4}^{4} x_{5}^{28} x_{6} + x_{1}^{3} x_{2}^{4} x_{3} x_{4} x_{5}^{30} x_{6} + x_{1} x_{2}^{6} x_{3} x_{4} x_{5}^{30} x_{6} \\
    &\quad + x_{1}^{3} x_{2} x_{3}^{4} x_{4} x_{5}^{30} x_{6} + x_{1}^{3} x_{2} x_{3} x_{4}^{4} x_{5}^{30} x_{6} + x_{1}^{3} x_{2}^{3} x_{3}^{5} x_{4}^{9} x_{5}^{16} x_{6}^{4} + x_{1}^{3} x_{2} x_{3}^{7} x_{4}^{9} x_{5}^{16} x_{6}^{4} \\
    &\quad + x_{1}^{3} x_{2}^{3} x_{3}^{5} x_{4} x_{5}^{24} x_{6}^{4} + x_{1}^{3} x_{2} x_{3}^{7} x_{4} x_{5}^{24} x_{6}^{4} + x_{1}^{3} x_{2}^{3} x_{3} x_{4}^{5} x_{5}^{24} x_{6}^{4} + x_{1}^{3} x_{2} x_{3} x_{4}^{7} x_{5}^{24} x_{6}^{4} \\
    &\quad + x_{1}^{3} x_{2}^{3} x_{3} x_{4} x_{5}^{28} x_{6}^{4} + x_{1}^{3} x_{2} x_{3} x_{4} x_{5}^{30} x_{6}^{4} + x_{1}^{3} x_{2}^{3} x_{3}^{12} x_{4}^{5} x_{5} x_{6}^{16} + x_{1}^{3} x_{2}^{4} x_{3}^{7} x_{4}^{9} x_{5} x_{6}^{16} \\
    &\quad + x_{1} x_{2}^{6} x_{3}^{7} x_{4}^{9} x_{5} x_{6}^{16} + x_{1}^{3} x_{2}^{3} x_{3}^{5} x_{4}^{12} x_{5} x_{6}^{16} + x_{1}^{3} x_{2} x_{3}^{7} x_{4}^{12} x_{5} x_{6}^{16} + x_{1}^{3} x_{2}^{3} x_{3}^{5} x_{4}^{9} x_{5}^{4} x_{6}^{16} \\
    &\quad + x_{1}^{3} x_{2} x_{3}^{7} x_{4}^{9} x_{5}^{4} x_{6}^{16} + x_{1}^{3} x_{2}^{3} x_{3}^{12} x_{4} x_{5} x_{6}^{20} + x_{1} x_{2} x_{3}^{14} x_{4}^{3} x_{5} x_{6}^{20} + x_{1}^{3} x_{2}^{3} x_{3} x_{4}^{12} x_{5} x_{6}^{20} \\
    &\quad + x_{1}^{3} x_{2}^{3} x_{3} x_{4} x_{5}^{12} x_{6}^{20} + x_{1} x_{2} x_{3}^{14} x_{4} x_{5} x_{6}^{22} + x_{1} x_{2} x_{3} x_{4}^{14} x_{5} x_{6}^{22} + x_{1} x_{2} x_{3} x_{4} x_{5}^{14} x_{6}^{22} \\
    &\quad + x_{1}^{3} x_{2}^{4} x_{3}^{7} x_{4} x_{5} x_{6}^{24} + x_{1} x_{2}^{6} x_{3}^{7} x_{4} x_{5} x_{6}^{24} + x_{1}^{3} x_{2}^{3} x_{3}^{5} x_{4}^{4} x_{5} x_{6}^{24} + x_{1}^{3} x_{2} x_{3}^{7} x_{4}^{4} x_{5} x_{6}^{24} \\
    &\quad + x_{1}^{3} x_{2}^{3} x_{3}^{4} x_{4}^{5} x_{5} x_{6}^{24} + x_{1}^{3} x_{2}^{4} x_{3} x_{4}^{7} x_{5} x_{6}^{24} + x_{1} x_{2}^{6} x_{3} x_{4}^{7} x_{5} x_{6}^{24} + x_{1}^{3} x_{2} x_{3}^{4} x_{4}^{7} x_{5} x_{6}^{24} \\
    &\quad + x_{1} x_{2} x_{3}^{6} x_{4}^{7} x_{5} x_{6}^{24} + x_{1}^{3} x_{2}^{3} x_{3}^{5} x_{4} x_{5}^{4} x_{6}^{24} + x_{1}^{3} x_{2} x_{3}^{7} x_{4} x_{5}^{4} x_{6}^{24} + x_{1}^{3} x_{2}^{3} x_{3} x_{4}^{5} x_{5}^{4} x_{6}^{24} \\
    &\quad + x_{1}^{3} x_{2} x_{3} x_{4}^{7} x_{5}^{4} x_{6}^{24} + x_{1}^{3} x_{2}^{3} x_{3}^{4} x_{4} x_{5} x_{6}^{28} + x_{1} x_{2} x_{3}^{6} x_{4}^{3} x_{5} x_{6}^{28} + x_{1}^{3} x_{2}^{3} x_{3} x_{4}^{4} x_{5} x_{6}^{28} \\
    &\quad + x_{1}^{3} x_{2}^{3} x_{3} x_{4} x_{5}^{4} x_{6}^{28} + x_{1}^{3} x_{2}^{4} x_{3} x_{4} x_{5} x_{6}^{30} + x_{1} x_{2}^{6} x_{3} x_{4} x_{5} x_{6}^{30} + x_{1}^{3} x_{2} x_{3}^{4} x_{4} x_{5} x_{6}^{30} \\
    &\quad + x_{1}^{3} x_{2} x_{3} x_{4}^{4} x_{5} x_{6}^{30} + x_{1}^{3} x_{2} x_{3} x_{4} x_{5}^{4} x_{6}^{30}.
\end{align*}

\subsection{The degree-40 correction polynomial}
\label{app:rank6-correction-polynomial}

The correction polynomial $\widetilde{\zeta}\in(P_6)_{40}$ in
\eqref{eq:rank6-eta-polynomial} has the following complete expansion.
It contains $4870$ distinct monomials and is recorded under the key
\texttt{zetatilde} in \path{results/manuscript_polynomials.json}.


%\section*{Acknowledgements}
%This article revisits questions considered in the author's earlier
%paper \url{https://doi.org/10.1007/s12215-024-01141-0}, which was
%subsequently retracted. I thank Nguyen Sum for the observations in
%\cite{Sumpre} concerning errors in manual calculations in that
%paper. The rank-four statements here are supported by the complete
%computations in the companion preprints \cite{Phuc2026,Phuc3-1}.
%The present article also establishes the density theorem and its
%iterated form and gives the explicit transfer calculations in
%homology degrees $17$ and $40$.

\medskip

\section*{Data Availability}
The data supporting the findings of this study are openly available in the GitHub repository and Zenodo archive referenced in the Appendix of this paper.

\end{document}